\documentclass[a4paper]{scrartcl}
\usepackage{graphicx} 
\usepackage{amsmath}
\usepackage{color}
\usepackage{xcolor}
\usepackage{multicol}
\usepackage{amssymb}
\usepackage{hyperref}
\usepackage[capitalize]{cleveref}

\def\d{\mathrm{d}}
\def\p{\partial}
\def\R{\mathbb{R}}

\definecolor{accent}{HTML}{1E3A5F}
\definecolor{rulegray}{HTML}{CBD5E1}
\definecolor{panelbg}{HTML}{F8FAFC}
\definecolor{muted}{HTML}{475569}

\hypersetup{
    colorlinks=true,
    urlcolor=accent,
    citecolor=accent
}

\title{Solving ODEs for Nonlinear Dynamics with Symplectic and Geometric Integration}
\subtitle{Handbook article}
\author{
Christian Offen \\
\small School of Mathematics, University of Birmingham, Birmingham, B15 2TT, UK
}
\date{}

\begin{document}

\maketitle

\noindent Citation information. Please cite the associated publication \cite{OffenHandbook}.\\

This handbook article discusses numerical methods for nonlinear differential equations with a specific focus on structure-preserving methods. Many differential equations exhibit geometric features that are related to conservation laws, such as energy conservation in autonomous, friction-less mechanical systems, or subtle properties such as that the equations of motions can be derived from a variational principle. A careful numerical treatment takes the special geometric structure into account, which can increase stability properties and accuracy in long-term simulations. This enables computational savings through large step-sizes and very long time horizons can be considered. The article adopts a handbook-style presentation of the material. For a more extensive introduction into the material and a more detailed discussion of theoretical aspects we refer to textbooks on numerical methods \cite{Iserlis2008,Ascher1998, Hairer1993,Butcher2016,DAmbrosio2023} and geometric numerical integration \cite{HLW2013,LeimkuhlerReich2005,DAmbrosio2023,sanz2018numerical} and will provide further references within the article. Survey articles with a stronger focus on simulation software include \cite{A09a,ArnoldBurgermeisterFuehrerHippmannRill11,Arnold14a}.

After an introduction of Runge--Kutta methods (\cref{sec:ODERK}) and linear multi-step methods (\cref{sec:LMS}), we will consider in \cref{sec:VarIntegrator} structure-preserving integration methods for differential equations that can be derived from a variational principle. This covers frictionless, undamped dynamical systems. \Cref{sec:CompositionSplittingMethods} introduces composition and splitting methods: the technique of compositions can be used to increase a method's order of convergence. Splitting methods split the right-hand side of a differential equations up into easy parts that can be integrated separately.
Finally, \cref{sec:SI} explains symplectic structure and its relevance for numerical computations and presents important symplectic integrators.

Methods for algebraic differential equations (DAEs) or for differential equations on manifolds, such as Lie group methods, are not covered in this chapter and we refer to \cite{Hairer1996,A09a,ArnoldBurgermeisterFuehrerHippmannRill11,Arnold14a}
or
\cite{BuddIserles1999,Iserles2000,HLW2013}, respectively.

Accompanying source code and further numerical examples are available at \url{https://github.com/Christian-Offen/handbook-geometric-integrators}

\section{Ordinary differential equations (ODEs) and Runge--Kutta methods}\label{sec:ODERK}

\subsection{Solution theory for ODEs}

Initial value problems are problems of the form
\begin{equation}\label{eq:1stOrderODE}
\dot y(t) = f(t,y(t)), \qquad y(t_0)=y_0,
\end{equation}
where an initial value $y_0 \in \R^n$ and a vector field $f \colon [t_0,T) \times \R^n \to \R^n$ are given and the curve $y\colon [t_0,T) \to \R^n$ with $T \in (t_0,\infty)$ or $T=\infty$ is sought.
For small enough $T>t_0$ existence and uniqueness of a solution $y$ is guaranteed, when $f$ fulfils the following regularity assumption (Picard-Lindelöf theorem \cite{Teschl2012}): the right hand side $f$
is continuous in $t$ and Lipschitz continuous in $y$ on a closed rectangular domain in $\R \times \R^n$ that contains $(t_0,y_0)$ as an interior point.

The problem is ubiquitous in the context of nonlinear dynamical systems. An example is given by
\begin{equation}\ddot q(t) = G(q(t)), \qquad q(t_0)=q_0,\, \dot q(t_0)=\dot q_0 \end{equation}
for a continuously differentiable function $G\colon \R^d \to \R^d$. This includes Newton's law of motion, where $q$ is a stacked vector of position vectors of point masses and $G(q) = M^{-1} \tilde{G}(q)$, where $\tilde G$ describes the forces acting on the particles and $M$ is a mass matrix. Setting $y^1(t)=q(t)$, $y^2(t)=\dot y^1(t)=\dot q(t)$ we have $n=2d$ and
\begin{equation}\label{eq:FirstOrderofNewton}
    \dot y(t) = \begin{pmatrix}
        \dot y^1(t)\\ \dot y^2(t)
    \end{pmatrix}
    = \begin{pmatrix}
        y^2(t) \\
        G(y^1(t))
    \end{pmatrix}, \qquad y(t_0)=(q_0,\dot q_0),
\end{equation}
which is of the form \eqref{eq:1stOrderODE} with $f(t,y)=\begin{pmatrix}
        y^2 \\
        G(y^1)
    \end{pmatrix} \in \R^d \times \R^d$.
As $f$ fulfils the regularity assumptions of the Picard-Lindelöf theorem, a solution $y\colon [t_0,T) \to \R^n$ exists and is unique for some $T>t_0$.

In this chapter, we look at various numerical methods to approximate solutions to \eqref{eq:1stOrderODE}. In particular, we will focus on the case, where the right hand side $f$ has certain geometric properties that are typical for mechanical systems. These relate to energy conservation in autonomous systems without external forces, for instance.

\subsection{Runge--Kutta methods}
Runge--Kutta methods constitute an important class of numerical methods to compute numerical solutions to \eqref{eq:1stOrderODE}.
Runge--Kutta methods are introduced and analysed in many textbooks including \cite{Hairer1993,HLW2013,Butcher2016,DAmbrosio2023,Dahmen2022}.
For historical remarks see \cite{BUTCHER1996}.

\subsubsection{Explicit Euler method -- a first example of a Runge--Kutta method}\label{sec:EulerFirstExample}
The simplest Runge--Kutta method is the {\em Explicit Euler method}: to a time step $h>0$ compute approximations of a solution $y$ of \eqref{eq:1stOrderODE} at times $t_k = t_0 + kh$ by iterating
\begin{equation}\label{eq:Euler}
    y_{k+1} = y_{k} + h f(t_{k},y_{k}). \quad k=0,1,\ldots
\end{equation}
Note: lower indices indicate iterates, not components.
For example, if $f(t,y) = y$ and $t_0=0$ then \eqref{eq:1stOrderODE} simplifies to
\begin{equation}\label{eq:ODEexp}
    \dot y(t) = y(t), \quad y(0)=y_0
\end{equation}
with exact solution $y(t)=e^ty_0$. The explicit Euler method yields \begin{equation}
    y_1 = (1+h)y_0, \ldots, y_k = (1+h)y_{k-1}, \quad k=1,2,\ldots
\end{equation}
which gives $y_k = (1+h)^k y_0$ as an approximation to the exact solution $y(kh) = e^{kh}$ for each $k \in \mathbb{N}$.
For a given $k$, let $\tilde y(t)$ denote the solution of the initial value problem
\begin{equation}\label{eq:localErrorIVP}
    \dot {\tilde y}(t)=\tilde y(t), \quad \tilde y(t_{k-1}) = y_{k-1}
\end{equation}
given as $\tilde{y}(t) = e^{t-t_{k-1}}y_{k-1}$.
The error in the $k$th step (local error) is $y_k-{\tilde y}(t_k) = (1+h-e^h)y_{k-1} = (-h^2/2-h^3/6-\ldots)y_{k-1}$. The local error term contains terms of order 2 and higher in $h$. Therefore, at a fixed time $T$, the local errors sum up to an error of order $\mathcal{O}(h)$ (first-order), which is the order of the Euler method.

In general, for differentiable right hand sides $f$, the Euler method applied to \eqref{eq:1stOrderODE} provides approximations with order of convergence 1 in the step-size on any bounded time interval $[t_0,T]$, provided that the exact solution exists.


\subsubsection{General Runge--Kutta formulas}

Numerical solutions to \eqref{eq:1stOrderODE} can be 
obtained by the following Runge--Kutta formulas: to a given approximation $y_k$ of $y(t_k)$ we can compute an approximation $y_{k+1}$ at time $t_{k+1} = t_k + h$ based on stage equations
\begin{equation}\label{eq:RKStageEQ}
    {\dot Y}_j = f\left(t_k+c_jh, y_k + h \sum_{i=1}^s a_{ji}{\dot Y}_i \right), \quad j=1,\ldots,s
\end{equation}
and
\begin{equation}\label{eq:RKResult}
y_{k+1} = y_k + h \sum_{j=1}^s b_j {\dot Y}_j
\end{equation}
for method specific coefficients $a_{ji},b_j,c_j \in \R$ that are often presented in a Butcher-tableau:
\begin{equation}\label{eq:ButcherTableau}
    \begin{array}{c|c c c c }
        c_1 & a_{11} & a_{12} & \ldots & a_{1s} \\
         \vdots & \vdots & \ddots & & \vdots\\
         \vdots & \vdots & & \ddots  & \vdots\\
        c_s & a_{s1} & a_{s2} & \ldots & a_{ss} \\
        \hline
         & b_1 & b_2 & \ldots & b_s
    \end{array}
\end{equation}
The stages ${\dot Y}_1,\ldots,{\dot Y}_s$ can be interpreted as approximations of the derivatives of $\dot y(t_k+hc_j)$.
Let $A=(a_{ji})_{1\le j,i\le s}$, $b=(b_j)_{j=1}^s$, $c=(c_j)_{j=1}^s$. If $A$ is a lower triangular matrix, the stage equations \eqref{eq:RKStageEQ} can be evaluated sequentially and the computation of $(t_{k+1},y_{k+1})$ from $(t_k,y_k)$ can proceed as follows:

\begin{enumerate}
    \item Compute the stages ${\dot Y}_1$, ${\dot Y}_2$, \ldots, ${\dot Y}_s$ sequentially using \eqref{eq:RKStageEQ}.
    \item Compute $y_{k+1}$ using \eqref{eq:RKResult} and set $t_{k+1}=t_k+h$.
\end{enumerate}

These methods are called {\em explicit}, as $y_{k+1}$ can be computed without solving algebraic equations. Explicit methods can be contrasted with {\em implicit} methods that require a combination of the method with a numerical algebraic solver. Examples will be provided in \cref{sec:IRK}.

Examples of explicit Runge--Kutta methods are provided in the following.

\subsubsection{Explicit Euler method}\label{sec:Euler}
The {\em explicit Euler method} \eqref{eq:Euler} can be considered as a Runge--Kutta method with one stage ($s=1$) and with Butcher tableau
\begin{equation}\label{eq:ButcherTableauEuler}
    \begin{array}{c|c }
        0 & 0  \\
        \hline
         & 1
    \end{array}
\end{equation}
This exactly describes the iteration \eqref{eq:Euler}. It constitutes a first-order method as explained in \cref{sec:EulerFirstExample}.

\subsubsection{Explicit midpoint rule (RK2)}\label{sec:RK2}
A second order method with two stages $(s=2)$ is the {\em explicit midpoint rule} defined by the Butcher tableau
\begin{equation}\label{eq:ButcherTableauEMP}
    \begin{array}{c|cc }
        0 & 0 & 0 \\
        1/2 & 1/2 & 0\\
        \hline
         & 0 & 1
    \end{array}.
\end{equation}
The calculation of $y_{k+1}$ from $(t_k,y_k)$ thus amounts to an evaluation of the formulas
\begin{align*}
    {\dot Y}_1 &= f(t_k,y_k)\\
    {\dot Y}_2 &= f(t_k+h/2, y_k + h{\dot Y}_1/2)\\
    y_{k+1} &=  y_k + h {\dot Y}_2.
\end{align*}
Other names are {\em modified Euler method} or {\em Euler--Heun method} \cite[p.133]{DAmbrosio2023}.

\subsubsection{Classical four-stage Runge--Kutta method (RK4)}\label{sec:RK4}
Another popular method is the following four stages method $(s=4)$ of order four defined by the Butcher tableau
\begin{equation}\label{eq:ButcherTableauEMP}
    \begin{array}{c|cccc }
        0 & 0 & 0 & 0&0\\
        1/2 & 1/2 & 0 & 0&0\\
        1/2&0&1/2&0&0\\
        1 & 0 &0&1&0\\
        \hline
         & 1/6 & 1/3 & 1/3 & 1/6
    \end{array}.
\end{equation}
The method is often referred to as {\em RK4} or {\em classical Runge--Kutta method}.
The value of $y_{k+1}$ is computed from $(t_k,y_k)$ as
\begin{align*}
    {\dot Y}_1 &= f(t_k,y_k)\\
    {\dot Y}_2 &= f(t_k+h/2, y_k + h {\dot Y}_1/2)\\
    {\dot Y}_3 &= f(t_k+h/2, y_k + h {\dot Y}_2/2)\\
    {\dot Y}_4 &= f(t_k+h, y_k + h {\dot Y}_3)\\
    y_{k+1} &= y_k + h({\dot Y}_1/6+{\dot Y}_2/3+{\dot Y}_3/3+{\dot Y}_4/6).
\end{align*}

Other popular higher order explicit Runge--Kutta methods include the Dormand-Prince method, Runge–Kutta–Fehlberg method, and Cash–Karp method, which compute 4th and 5th order approximations of solutions and use the difference for estimating local errors and adaptive step-size control \cite{Butcher2016}. Thus, they are called {\em adaptive}.
Verner methods \cite{SharpVerner1994,Verner1991} follow a similar strategy.
These explicit Runge--Kutta methods are computationally efficient, adaptive, and are default choices in many software libraries such as in the ode integrator suite of MATLAB \cite{MATLABODE} (see also \cite[§12]{Higham2016}), in the Julia package {\ttfamily SciML/DifferentialEquations.jl} \cite{DifferentialEquations.jl-2017} or the Python package {\ttfamily scipy.integrate} \cite{2020SciPy-NMeth}. However, when the differential equation is numerically stiff, i.e.\ requires tiny step-sizes $h$ to avoid numerical instability, explicit methods can become inefficient and implicit methods are preferred. This can occur, for instance, when the solution contains modes of vastly different scales \cite[§4]{Iserlis2008}, also see \cite{Hairer1996,A09a}.
Implicit Runge--Kutta methods are reviewed in the following.

\subsubsection{Implicit Runge--Kutta methods}\label{sec:IRK}

When $A$ in \eqref{eq:ButcherTableau} does not have any special structure such as strict lower triangular structure, the stage equations \eqref{eq:RKStageEQ} define a system of nonlinear equations that need to be solved for the stages ${\dot Y}_1,\ldots,{\dot Y}_s$. Such methods are {\em implicit methods}. To solve for the stages a nonlinear solver is employed.
This can be worthwhile for stiff problems, for which explicit methods would require extremely small step-sizes to converge. 
Several approaches for solving the nonlinear stage equations are compared in \cite[§VIII.6.2]{HLW2013} or \cite[\S 5]{sanz2018numerical}: while for highly stiff problems (simplified) Newton iterations can be preferable \cite[\S 7]{DAmbrosio2023}, simple fixpoint iterations are often competitive.

For fixed point iterations it is beneficial to solve for the scaled stages $h{\dot Y}_1,\ldots,h{\dot Y}_s$ instead. For an implementation in programming languages that support vector and matrix data-types such as Julia, Matlab, or Python, it can be convenient to represent the rescaled stages $h{\dot Y}_1,\ldots,h{\dot Y}_s \in \R^n$ as a matrix $h{\dot Y} \in \R^{n \times s}$ and define the map
\[F(h{\dot Y}) = h f.(t_k + hc^\top,y_k + h{\dot Y}\cdot A^\top).\]
The map $F$ denotes a function that evaluates the rescaled right hand sides of \eqref{eq:RKStageEQ} and outputs the results in an $n\times s$-dimensional matrix. Here $t_k + hc^\top$ describes component-wise addition, $h{\dot Y}\cdot A^\top$ a matrix-matrix product and the summation in $y_k + h{\dot Y}\cdot A^\top$ means that $y_k$ is added to each column of $h{\dot Y}\cdot A^\top$.
Finally, the notation $f.(\cdot )$ means that the function $f$ is applied to each column of $(t_k + hc^\top,y_k + h{\dot Y}\cdot A^\top)$, i.e.\ $f(t_k+hc_i, (y_k + h{\dot Y}\cdot A^\top)_j )$ is evaluated for $j=1,\ldots,s$ and the result written column by column into an $n \times s$-dimensional matrix\footnote{In the Julia programming language this can be achieved by the command {\ttfamily eachcol}, i.e.\ {\ttfamily F(hY)=h*hcat(f.(eachcol(tk.+h*c'),eachcol(yk .+ hY*A'))...)}. }. Here $(y_k + h{\dot Y}\cdot A^\top)_j$ denotes the $j$th column of $y_k + h{\dot Y}\cdot A^\top$. 
 
Another option is to stack the stages on top of one another rather than to write them into a matrix. Operations then require the use of Kronecker products, see \cite[\S 7.6]{DAmbrosio2023} or \cite[\S 5.4]{sanz2018numerical}, which is avoided here. 

A general Runge--Kutta tableau consisting of $A$, $b$ and $c$ defines $F$ as above.
The procedure to compute $(t_{k+1},y_{k+1})$ from $(t_k,y_k)$ is as follows:

\begin{enumerate}
    \item Compute the stages ${\dot Y}_1$, ${\dot Y}_2$, \ldots, ${\dot Y}_s$ as follows:
    \begin{enumerate}
        \item Initialize $h{\dot Y}_{\mathrm{old}} \gets 0 \in \R^{n \times s}$ and $h{\dot Y}_{\mathrm{new}} \gets F(h{\dot Y}_{\mathrm{old}})$.
        \item  While $\| h{\dot Y}_{\mathrm{new}} - h{\dot Y}_{\mathrm{old}}\|>\mathrm{TOL}$, set $h{\dot Y}_{\mathrm{old}} \gets h{\dot Y}_{\mathrm{new}}$, $h{\dot Y}_{\mathrm{new}} \gets F(h{\dot Y}_{\mathrm{old}})$.\label{item:WhileLoopImplicitRK}
    \end{enumerate}
    \item Set $y_{k+1} = y_k + h{\dot Y}_{\mathrm{new}}\cdot b$, where $b$ is considered as a column vector and $h{\dot Y}_{\mathrm{new}}\cdot b$ denotes a matrix-vector product.
\end{enumerate}
In the procedure above, $\mathrm{TOL}$ denotes a user-defined tolerance.
The computations may be aborted and an error thrown when a maximal number of iterations is exceeded in \eqref{item:WhileLoopImplicitRK}.

When $A$ is triangular with some non-zero entries on the diagonal, the method is called {\em diagonally-implicit} and specialised algorithms are available \cite{Burrage1980,Alexander1977,Hairer1993,Lambert1992}. Moreover, we refer to \cite[\S 7.6.4]{DAmbrosio2023} or \cite[\S 5.4]{sanz2018numerical} for Newton-solver based implementations of implicit Runge--Kutta methods and proceed with fixpoint iterations as nonlinear solver in the following.

\subsubsection{Implicit Euler method}
The simplest implicit Runge--Kutta method is the {\em implicit Euler method} (also known as {\em backward Euler method}) defined by the Butcher tableau
\begin{equation}\label{eq:ButcherTableauEMP}
    \begin{array}{c|c }
        1&1\\
        \hline
         & 1
    \end{array}.
\end{equation}
It is of first order. The Runge--Kutta procedure amounts to solving $h{\dot Y}_1 = hf(t_k+h,y_k+h{\dot Y}_1)$ for $h{\dot Y}_1$ using fixed point iterations with the map $F(h{\dot Y}_1) = hf(t_k+h,y_k+h{\dot Y}_1)$ and then setting $y_{k+1} = y_k + h{\dot Y}_1$.

\subsubsection{Implicit midpoint rule}\label{sec:MP}
The {\em implicit midpoint rule} is defined by the Butcher tableau
\begin{equation}\label{eq:ButcherTableauMP}
    \begin{array}{c|c }
        1/2&1/2\\
        \hline
         & 1
    \end{array}.
\end{equation}
It is of second order. The Runge--Kutta procedure amounts to solving $h{\dot Y}_1 = f(t_k+h/2,y_k+h{\dot Y}_1/2)$ for $h{\dot Y}_1$ using fixed point iterations with the map $F(h{\dot Y}_1) = hf(t_k+h/2,y_k+h{\dot Y}_1/2)$ and then setting $y_{k+1} = y_k + h{\dot Y}_1$.

\subsubsection{Trapezoidal rule}\label{sec:trapezoidal}
Another implicit method of second order is the {\em trapezoidal rule} or {\em Crank-Nicolson scheme} defined by the Butcher tableau
\begin{equation}\label{eq:ButcherTableauMP}
    \begin{array}{c|c c }
    0&0&0\\
        1&1/2&1/2\\
        \hline
         & 1/2&1/2
    \end{array}.
\end{equation}
The Runge--Kutta procedure amounts to setting $h{\dot Y}_1 = hf(t_k,y_k)$, fixed point iterations with the map $F(h{\dot Y}_2) = hf(t_k+h/2,y_k+h{\dot Y}_1/2+h{\dot Y}_2/2)$ to determine $h{\dot Y}_2$, and then setting $y_{k+1} = y_k + h{\dot Y}_1/2+h{\dot Y}_2/2$.

\begin{figure}
    \centering
    \includegraphics[width=0.3\linewidth]{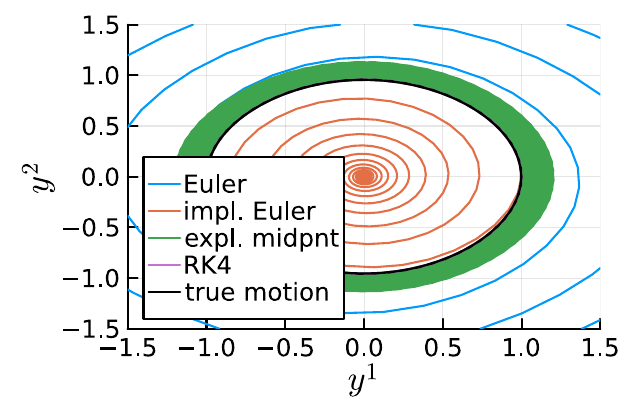}
    \includegraphics[width=0.3\linewidth]{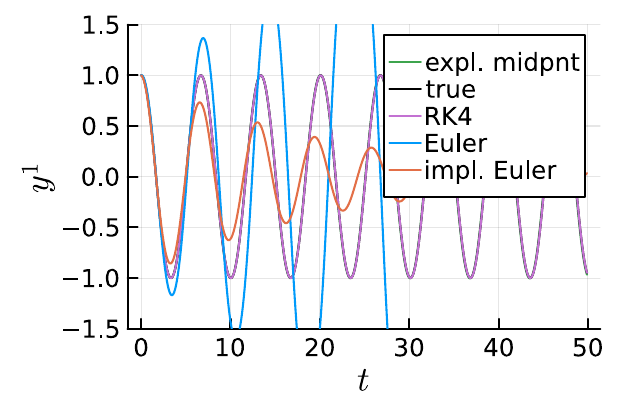}
    \includegraphics[width=0.3\linewidth]{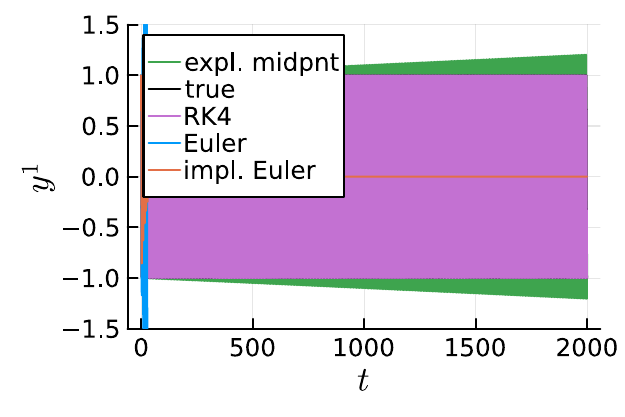}
     \includegraphics[width=0.3\linewidth]{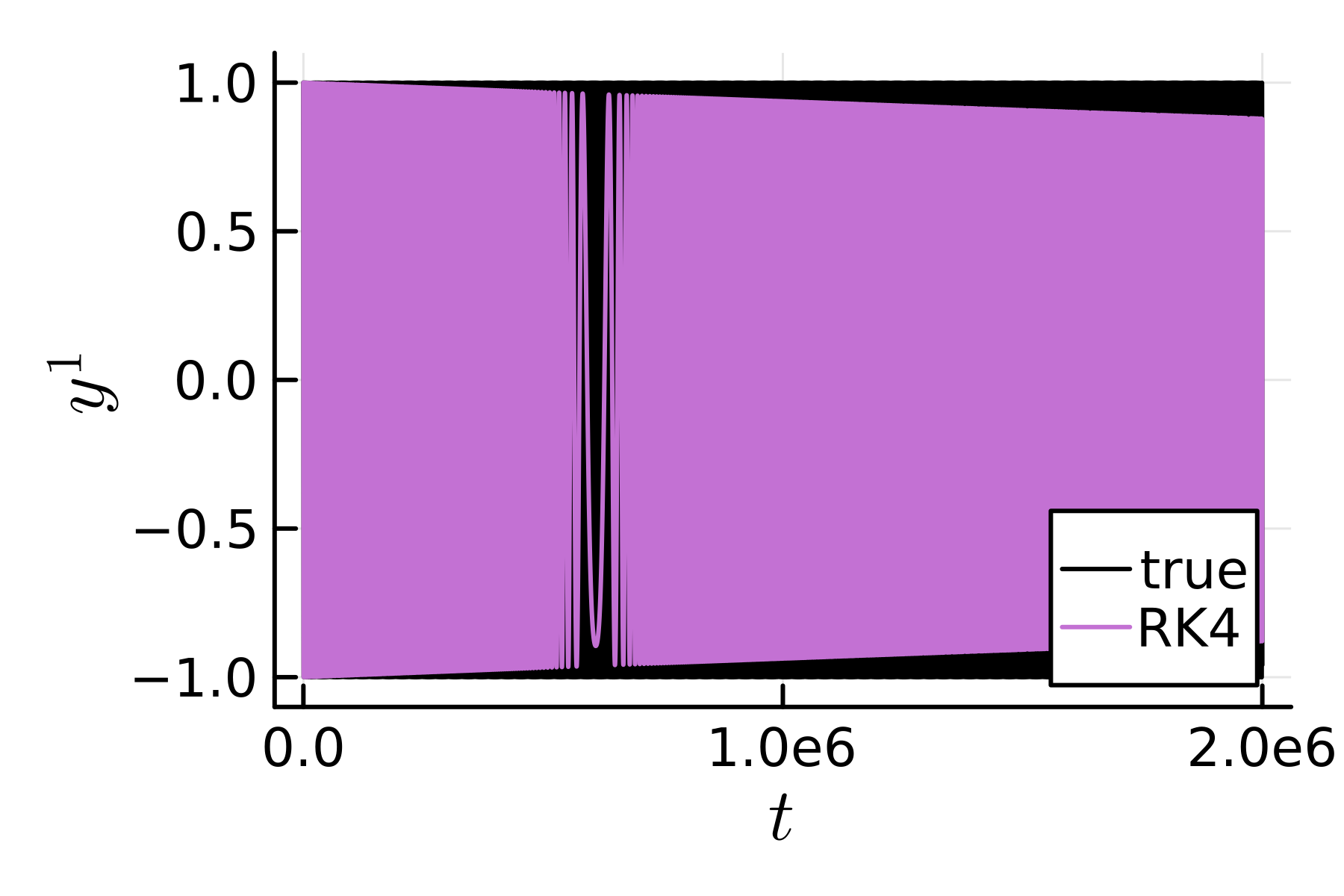}
    \includegraphics[width=0.3\linewidth]{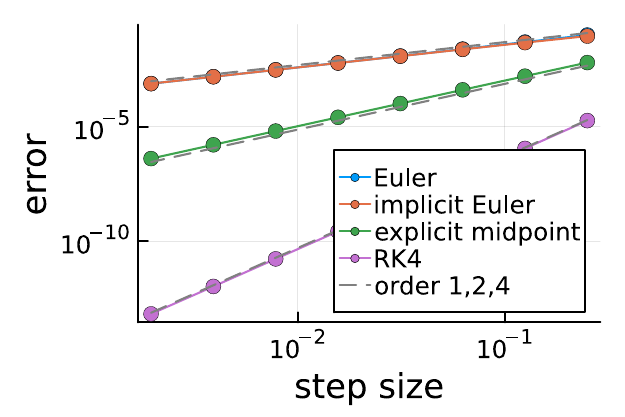}
    \caption{
    	Phase dynamics plots for several Runge--Kutta methods for the mathematical pendulum $\dot y(t)=(y^2,G(y^1))$, with $G(y^1) = -\sin(y^1)$ (exact solution from \cite{Brizard2009}) and step-size $h=0.1$.
    	The fourth-order prediction is visually undistinguishable from the true motion until time $t=2000$, while the lower order methods show artificial increases or decreases in amplitude. The 4th order RK4 shows a slightly decreasing amplitude over very long times (bottom left - only every 200th point plotted).
    	Right-bottom: convergence of the error at time $t=1$ as $h$ is decreased. The slope in log-log scale corresponds to the approximation order as the step-size $h$ decreases.}
    \label{fig:convergenceRK}
\end{figure}

Further, examples of higher order implicit Runge--Kutta method will be given in \cref{sec:GaussLegendre} (Gauss-Legendre methods). A numerical experiment on the pendulum equation and convergence plots for some explicit and implicit Runge--Kutta methods are contained in \cref{fig:convergenceRK}. It illustrates the benefit of high order methods for accurate computations over lower order methods.

\subsubsection{Software packages}
Efficient, general purpose implementations of Runge--Kutta methods combine the described integration methods with adaptive selection strategies of the step-size $h$. These are based on estimates of the error in an integration step (local error). Implementations of these and other methods can be found in the Julia package {\ttfamily SciML/DifferentialEquations.jl} \cite{DifferentialEquations.jl-2017}, in the Python package {\ttfamily scipy.integrate} \cite{2020SciPy-NMeth}, or in Matlab \cite{MATLABODE} (see also \cite[§12]{Higham2016}).
The Runge--Kutta coefficients of highly efficient Runge--Kutta methods implemented in {\ttfamily SciML/DifferentialEquations.jl}, including Verner methods \cite{SharpVerner1994,Verner1991}, can be found in \cite{URLRKTablesSciML}.

A suite of highly optimised solvers for nonlinear differential equations has been developed within the SUNDIALS project \cite{gardner2022sundials,hindmarsh2005sundials,reynolds2023arkode} and implemented in the programming language C based on previous implementations in Fortran, including support for parallelisation and GPU accelerated computing \cite{balos2021enabling}. Many solvers in the aforementioned packages are either based on or directly call implementations from the SUNDIALS project.

\subsection{Partitioned Runge--Kutta methods}\label{sec:PRK}

Partitioned Runge--Kutta methods consider a splitting of \eqref{eq:1stOrderODE} of the variable $y \in \R^n$ into two sets of variables $q \in \R^{n_1},p \in \R^{n_2}$ with $n=n_1+n_2$ such that $y=(q,p)$, i.e.\ we consider differential equations of the form
\begin{equation}\label{eq:OdeSplit}
    \begin{split}
    \dot q(t) &= f_1(q(t),p(t)), \quad q(t_0)=q_0\\
    \dot p(t) &= f_2(q(t),p(t)), \quad p(t_0)=p_0.    
    \end{split}
\end{equation}
Such splittings occur, for instance, when rewriting higher-order differential equations in first-order form \eqref{eq:FirstOrderofNewton} or in Hamiltonian systems, as we will see later.
To a pair of Butcher tableaus of $s$-stage Runge--Kutta methods
\begin{equation}\label{eq:ButcherTableauPRK}
    \begin{array}{c|c c c c }
        c_1 & a_{11} & a_{12} & \ldots & a_{1s} \\
         \vdots & \vdots & \ddots & & \vdots\\
         \vdots & \vdots & & \ddots  & \vdots\\
        c_{s} & a_{s 1} & a_{s 2} & \ldots & a_{ss} \\
        \hline
         & b_1 & b_2 & \ldots & b_{s}
    \end{array} \quad
    \begin{array}{c|c c c c }
        \overline c_1 &  \overline a_{11} & \overline a_{12} & \ldots &  \overline a_{1s} \\
         \vdots & \vdots & \ddots & & \vdots\\
         \vdots & \vdots & & \ddots  & \vdots\\
         \overline c_{s} & \overline a_{s1} & \overline a_{s2} & \ldots & \overline a_{ss} \\
        \hline
         & \overline b_1 & \overline b_2 & \ldots & \overline b_{s}
    \end{array}
\end{equation}
stage equations to \eqref{eq:OdeSplit} are defined as the following nonlinear system of equations: for $j=1,\ldots,s$
\begin{equation}\label{eq:PRKStage}
\begin{split}
    {\dot Q}_j &= f_1\left( q_k + h \sum_{i_1=1}^{s} a_{j i_1} {\dot Q}_{i_1}, p_k + h \sum_{i_2=1}^{s} \overline a_{j i_2} {\dot P}_{i_2} \right)\\
    {\dot P}_j &= f_2\left( q_k + h \sum_{i_1=1}^{s} a_{j i_1} {\dot Q}_{i_1}, p_k + h \sum_{i_2=1}^{s} \overline a_{j i_2} {\dot P}_{i_2} \right).
\end{split}
\end{equation}
Update equations for $q$ and $p$ are defined as
\begin{equation}\label{eq:PRKFinal}
    \begin{split}
        q_{k+1} &= q_k + h \sum_{j_1=1}^{s} b_{j_1} {\dot Q}_{j_1}\\
        p_{k+1} &= p_k + h \sum_{j_2=1}^{s} \overline b_{j_2} {\dot P}_{j_2}.
    \end{split}
\end{equation}

In analogy to Runge--Kutta methods, partitioned Runge--Kutta methods are explicit methods when the matrices $A=(a_{ji})_{1\le j,i \le s}$ and $\overline A=(\overline a_{ji})_{1\le j,i \le s}$ are lower left triangular matrices:
given $(q_k,p_k)$
\begin{enumerate}
    \item compute the stages $({\dot Q}_1,{\dot P}_1)$, $({\dot Q}_2,{\dot P}_2)$, \ldots, $({\dot Q}_s,{\dot P}_s)$ sequentially using \eqref{eq:PRKStage}.
 \item Evaluate \eqref{eq:PRKFinal} to compute $q_{k+1},p_{k+1}$.
\end{enumerate}

When no explicit computation of the stages ${\dot Q}_j,{\dot P}_j$ is possible, again fixed point iterations can be employed. For this, consider the map $f=(f_1,f_2)$. A matrix $h{\dot Y} \in \R^{n \times s}$ can be split after the $n_1$st row into two blocks $h{\dot Q} \in \R^{n_1 \times s}$, $h{\dot P} \in \R^{n_2 \times s}$. Consider the map $F(h{\dot Y}) = h f.(q_k +  h{\dot Q} \cdot A^\top, p_k +  h{\dot P} \cdot \overline A^\top)$ using the same conventions as in the Runge--Kutta case, i.e.\ the sums are evaluated column-wise, $\cdot$ denotes standard matrix-matrix products, $f.$ means that $f$ is applied column-wise to its input arguments, i.e.\ $h f.((q_k +  h{\dot Q} \cdot A^\top)_j, (p_k +  h{\dot P} \cdot \overline A^\top)_j)$ is evaluated for each $j$ and the columns are assembled into a matrix of size $\R^{n \times s}$.\footnote{In the Julia programming language this can be achieved by the command {\ttfamily eachcol}, i.e.\ {\ttfamily F(hY)=h*hcat(f.(eachcol(qk .+ hY[:,1:s]*A'),eachcol(pk .+ hY[:,s+1:end]*overlineA'))...)}.}

The procedure to compute $(q_{k+1},p_{k+1})$ from $(q_k,p_k)$ is as follows:

\begin{enumerate}
    \item Compute the stages 
    as follows:
    \begin{enumerate}
        \item Initialize $h{\dot Y}_{\mathrm{old}} \gets 0 \in \R^{n \times s}$, $h{\dot Y}_{\mathrm{new}} \gets F(h{\dot Y}_{\mathrm{old}})$.
        \item  While $\| h{\dot Y}_{\mathrm{new}} - h{\dot Y}_{\mathrm{old}}\|>\mathrm{TOL}$, set $h{\dot Y}_{\mathrm{old}} \gets h{\dot Y}_{\mathrm{new}}$, $h{\dot Y}_{\mathrm{new}} \gets F(h{\dot Y}_{\mathrm{old}})$.\label{item:WhileLoopImplicitPRK}
    \end{enumerate}
    
    \item Split the matrix $h{\dot Y}_{\mathrm{new}}$ after the $n_1$st into two blocks $h{\dot Q}_{\mathrm{new}} \in \R^{n_1 \times s}$, $h{\dot P}_{\mathrm{new}} \in \R^{n_2 \times s}$.
    
    \item Set $q_{k+1} = q_k + h{\dot Q}_{\mathrm{new}}\cdot b$ and $p_{k+1} = p_k + h{\dot P}_{\mathrm{new}}\cdot \overline b$, where $b$, $\overline b$ are considered as column vectors and $h{\dot Q}_{\mathrm{new}}\cdot b$, $h{\dot P}_{\mathrm{new}}\cdot b$ denote matrix-vector products.
    
\end{enumerate}
In the procedure above, $\mathrm{TOL}$ denotes a user-defined tolerance.
The computations may be aborted and an error thrown when a maximal number of iterations is exceeded in \eqref{item:WhileLoopImplicitPRK}.

\subsubsection{Symplectic Euler method} The pair of Butcher tableaus
\[ \begin{array}{c|c}
1&1\\ \hline & 1
\end{array} 
\qquad
 \begin{array}{c|c}
 0& 0 \\ \hline & 1
\end{array}.\]
corresponds to the {\em symplectic Euler method}. As the dependence on $p$ is explicit, we can compute $(q_{k+1},p_{k+1})$ from $(q_k,p_k)$ is as follows:
\begin{enumerate}
    \item Compute $h{\dot Q}_1$ as the fixed point of the map $F(h{\dot Q}_1) = hf_1(q_k+h{\dot Q}_1,p_k)$ using fixed point iterations.
    \item  Set $q_{k+1} = q_k + h{\dot Q}_1$, $p_{k+1} = p_k + hf_2(q_{k+1},p_k)$.
\end{enumerate}
The symplectic Euler method is first-order accurate. It is an explicit method when $f_1$ does not depend on $q$. This occurs, for instance, in \eqref{eq:FirstOrderofNewton}, which covers many mechanical problems.

\subsubsection{Störmer--Verlet scheme}\label{sec:StoermerVerlet}
A second order accurate scheme is the \emph{Störmer--Verlet} scheme \cite{HairerLubichWanner2003}, defined by the Butcher tableaus
\[
\begin{array}{c|c c} 0&0&0 \\  1 & 1/2 & 1/2\\ \hline  & 1/2 & 1/2 \end{array} 
\qquad
 \begin{array}{c|c c} 1/2&1/2&0 \\  1/2 & 1/2 & 0\\  \hline & 1/2 & 1/2 \end{array}.
 \]
We can compute $(q_{k+1},p_{k+1})$ from $(q_k,p_k)$ is as follows:
\begin{enumerate}
    \item Compute $h{\dot P}_1$ as the fixed point of the map $F_1(h{\dot P}_1)=hf_2(q_k,p_k + \frac 12 h{\dot P}_1)$ using fixed point iterations.
    \item Set $h{\dot Q}_1 = hf_1(q_k,p_k + \frac 12 h{\dot P}_1)$.
    \item Compute $h{\dot Q}_2$ as the fixed point of the map $F_2(h{\dot Q}_2)=hf_1(q_k+\frac 12 h{\dot Q}_1+ \frac 12 h{\dot Q}_2,p_k+\frac 12 h{\dot P}_1)$ using fixed point iterations.
    \item Set $h{\dot P}_2 = hf_2(q_k+\frac 12 h{\dot Q}_1+ \frac 12 h{\dot Q}_2,p_k+\frac 12 h{\dot P}_1)$
    \item Set $q_{k+1} = q_k + \frac 12 (h{\dot Q}_1+h{\dot Q}_2)$, $p_{k+1} = p_k + \frac 12 (h{\dot P}_1+h{\dot P}_2)$.
\end{enumerate}
The scheme is explicit when $f_1$ does not depend on $q$ and $f_2$ does not depend on $p$. It was originally developed for second order differential equations only \cite{Verlet1967}. 
A numerical experiment with the Störmer-Verlet scheme will be presented in \cref{fig:LongTermEnergy}.

Further examples (Lobatto pairs) will be provided in \cref{sec:LobattoPairs}.
For partitioned Runge--Kutta methods especially devoted to 2nd order differential equations (Nyström methods), we refer to \cite[II.14]{Hairer1993}.
For numerical methods for algebraically constrained differential equations (DAE) including equations of the form $C\dot y = f(t,y)$, where $C$ is a singular matrix, we refer to \cite{Hairer1996,A09a,ArnoldBurgermeisterFuehrerHippmannRill11,Arnold14a}, which include reviews of software tools as well. For further methods for differential equations whose solutions are constrained to manifolds, see \cite{BuddIserles1999,Iserles2000,HLW2013}, for instance.

\section{Linear multi-step methods}\label{sec:LMS}

When a numerical one-step method, such as a Runge--Kutta method, is applied to an initial value problem
\begin{equation}\label{eq:ODEMultiStep}
	\dot y(t) = f(t,y(t)), \quad y(t_0)=y_0
\end{equation}
then each step $y_{k+1}$ in the numerical integration is calculated based on the previous step $y_{k}$ only. Higher order methods require several evaluations of $f$ in each step. 
Linear multi-step methods, in contrast, use the values of several previous steps $y_k,y_{k-1}$, $y_{k-2}$, $\ldots$, $y_{k-s+1}$ and re-use the evaluations of $f$ from previous steps for the prediction of $y_{k+1}$.
This is beneficial when $f$ is expensive to evaluate.
We review the most popular multi-step methods; for a more extensive treatment, see \cite[§3]{Hairer1993} or \cite[§4]{Butcher2016}.

\subsection{Explicit Adams methods (Adams--Bashforth methods)}\label{sec:AB}

{\em Explicit Adams methods} or {\em Adams--Bashforth} methods (AB) constitute a family of explicit multi-step methods. 
For a step-size $h$ and a differential equation \eqref{eq:ODEMultiStep} define the following schemes $\mathrm{AB}_1$, $\mathrm{AB}_2$, $\mathrm{AB}_3$, $\mathrm{AB}_4$, and $\mathrm{AB}_5$:

\begin{align*}
	(\mathrm{AB}_1) \quad  y_{k+1}&=y_{k}+h f_k\\
	(\mathrm{AB}_2)\quad  y_{k+2}&=y_{k+1}+h\left({\frac {3}{2}}f_{k+1}-{\frac {1}{2}}f_{k}\right),\\
	(\mathrm{AB}_3)\quad y_{k+3}&=y_{k+2}+h\left({\frac {23}{12}}f_{k+2}-{\frac {16}{12}}f_{k+1}+{\frac {5}{12}}f_{k}\right),	\\
	(\mathrm{AB}_4) \quad y_{k+4}&=y_{k+3}+h\Big({\frac {55}{24}}f_{k+3}-{\frac {59}{24}}f_{k+2}+{\frac {37}{24}}f_{k+1}
	 -{\frac {9}{24}}f_{k}\Big),\\
	(\mathrm{AB}_5)\quad y_{k+5}&=y_{k+4}+h\Big({\frac {1901}{720}}f_{k+4}-{\frac {2774}{720}}f_{k+3}+{\frac {2616}{720}}f_{k+2}\\
	&\qquad \qquad \quad-{\frac {1274}{720}}f_{k+1}+{\frac {251}{720}}f_{k}\Big)
\end{align*}
denoting $f_{k+j} = f(t_0+(k+j)h,y_{k+j})$, $j=0,\ldots,4$.
Notice that $\mathrm{AB}_1$ is the explicit Euler method --- \cref{sec:Euler}, a first-order method. The scheme described by the formula $\mathrm{AB}_s$ ($s\in \{1,2,3,4,5\}$) is of order $s$. However, it requires sufficiently accurate starting values: let us denote $t_k = k h + t_0$. To compute approximations to the solution $y(t_0+h),y(t_0+2h),\ldots$ of \eqref{eq:ODEMultiStep} with the Adams--Bashforth method of a given order $s \in \{1,2,3,4,5\}$, the computational procedure is as follows.

\subsubsection{Algorithmic Procedure}
\begin{enumerate}
	
	\item Starting procedure:
	
	\begin{enumerate}
		
		\item\label{it:StartingProcedure}
		Compute approximations $y_1$, $y_2$,$\ldots$, $y_{s-1}$ to $y(t_1)$, $\ldots$, $y(t_{s-1})$ with order of accuracy at least $s$, e.g.\ with a Runge--Kutta method. 
		
		\item Set $f_{k} = f(t_{k},y_{k})$ for $k=0,\ldots,s-2$. Typically, these values have been computed in \eqref{it:StartingProcedure} already.
		
	\end{enumerate}

	
	\item\label{it:IterationMultiStep} Iteration: for $k=0,1,2,\ldots$
	
	\begin{enumerate}
		\item Set $f_{s+k-1} = f(t_{s+k-1},y_{s+k-1})$.
		\item Compute $y_{k+s}$ with $\mathrm{AB}_s$.
		
	\end{enumerate}

\end{enumerate}

Each step in \cref{it:IterationMultiStep} requires only one evaluation of the differential equation's right hand side.
Some alternative starting procedures are discussed in \cite[§4, Sec.~401]{Butcher2016},\cite{Grear1980}.


\subsubsection{Example AB$_2$}
Consider $s=2$ to obtain a second order method.

\begin{enumerate}

\item Starting procedure:
	
	\begin{enumerate}
		
		\item
		Compute $y_1$ using RK2 (\cref{sec:RK2}) or another second-order method.
		
		\item Set $f_{0} = f(t_{0},y_{0})$.
		
	\end{enumerate}

\item Iteration: for $k=0,1,2,\ldots$
	
	\begin{enumerate}
		\item Set $f_{k+1} = f(t_{k+1},y_{k+1})$.
		\item Set
		\[
        y_{k+2}=y_{k+1}+h\left({\frac {3}{2}}f_{k+1}-{\frac {1}{2}}f_{k}\right).
        \]
	\end{enumerate}

\end{enumerate}

\subsection{Adams--Bashforth-Moulton methods}

The {\em Implicit Adams methods} or {\em Adams--Moulton methods} (AM) are similar to the methods of \cref{sec:AB} but are implicit.
While the implicit nature of the method requires solving an algebraic equation in every time-step, they can be used as a corrector method in combination with AB to raise the methods order and to increase its numerical stability. However, for highly stiff problems {\em backward differentiation formulae} (BDF) introduced in \cref{sec:BDF} are preferred \cite{Hairer1996,dattani2008linearmultistepnumericalmethods}.

When the implicit AM is employed in combination with AB, AB is used to obtain good initial guesses for the solution of the nonlinear equation that AM requires. Such a combination is referred to as {\em Adams--Bashforth--Moulton method} (ABM). In contrast to simple AB, the order of ABM is increased by 1.

Define the following formulas:
\begin{align*}
	(\mathrm{AM}_0)\quad	y_{k\phantom{+0}}&=y_{k-1}+h f(t_k,y_k),\\
	(\mathrm{AM}_1)\quad	y_{k+1}&=y_{k}+{\frac {1}{2}}h\left(f(t_{k+1},y_{k+1})+f_k\right),\\
	(\mathrm{AM}_2)\quad	y_{k+2}&=y_{k+1}+h\left({\frac {5}{12}}f(t_{k+2},y_{k+2})+{\frac {8}{12}}f_{k+1}-{\frac {1}{12}}f_k\right),\\
	(\mathrm{AM}_3)\quad	y_{k+3}&=y_{k+2}+h\left({\frac {9}{24}}f(t_{k+3},y_{k+3})+{\frac {19}{24}}f_{k+2}-{\frac {5}{24}}f_{k+1}+{\frac {1}{24}}f_k\right),\\
	(\mathrm{AM}_4)\quad	y_{k+4}&=y_{k+3}+h\Big({\frac {251}{720}}f(t_{k+4},y_{k+4})+{\frac {646}{720}}f_{k+3}-{\frac {264}{720}}f_{k+2}\\
	& \qquad \qquad \quad +{\frac {106}{720}}f_{k+1}-{\frac {19}{720}}f_k\Big)
\end{align*}
denoting $f_{k+j} = f(t_0+(k+j)h,y_{k+j})$, $j=0,1,2,3$.

Let us denote $t_k = k h + t_0$. To compute approximations to the solution $y(t_0+h),y(t_0+2h),\ldots$ of \eqref{eq:ODEMultiStep} with the Adams--Bashforth--Moulton method $\mathrm{ABM}_s$ of order $s+1$ ($s\in \{0,1,2,3,4\}$), the computational procedure is as follows.
For $s=0$ the method reduces to the implicit Euler method. For $s\ge 1$ use the following algorithm consisting of a starting procedure and iterations:

\subsubsection{Algorithmic Procedure for ABM$_s$}
\begin{enumerate}
	
	\item Starting procedure:
	
	\begin{enumerate}
		
		\item\label{it:StartingProcedureABM}
		Compute approximations $y_1$, $y_2$,$\ldots$, $y_{s-1}$ to $y(t_1)$, $\ldots$, $y(t_{s-1})$ with order of accuracy at least $s+1$, e.g.\ with a Runge--Kutta method. 
		
		\item Set $f_{k} = f(t_{k},y_{k})$ for $k=0,\ldots,s-2$. Typically, these values have been computed in \eqref{it:StartingProcedureABM} already.
		
	\end{enumerate}

	
	\item\label{it:IterationMultiStepABM} Iteration: for $k=0,1,2,\ldots$
	
	\begin{enumerate}
		\item Set $f_{s+k-1} = f(t_{s+k-1},y_{s+k-1})$.
		\item\label{it:NonLinearSolveABMPredict}  Evaluate the explicit $\mathrm{AB}_s$ to obtain an approximation $\tilde{y}_{s+k}$ to $y(t_0+(s+k)h)$.
		\item\label{it:NonLinearSolveABM} Solve the (potentially nonlinear) equation $\mathrm{AM}_s$ for $y_{s+k}$ using an iterative solver initialized with $\tilde{y}_{s+k}$ as an initial guess, e.g.\ using fixpoint iterations. Also see \cite{kotsireas2022surveymethodssolvingsystems,kotsireas2022surveyIImethodssolvingsystems} for surveys on numerical root-finding methods.

		
	\end{enumerate}

\end{enumerate}

Compared with a simple application of Adams--Bashforth, the additional nonlinear solve in \eqref{it:NonLinearSolveABM} of the Adams--Bashforth--Moulton method increases the order by 1 while efficiently using force evaluations of previous steps of the computational procedure.
The method can be interpreted as a predictor-corrector method as an approximation $\tilde y_{s+k}$ is predicted in \eqref{it:NonLinearSolveABMPredict} using the explicit Adams--Bashforth method AB$_s$ and is then corrected in \eqref{it:NonLinearSolveABM} using the implicit formula AM$_s$.
We remark that the AB and ABM families allow for dynamical shifting between higher and lower order methods. For a discussion of these techniques, for further multi-step methods and their analysis, and for an approach to adaptive time-stepping in a multi-step context, we refer to \cite[§3]{Hairer1993}, \cite[§4]{Butcher2016}, \cite{HLW2013,Iserlis2008}.

\subsubsection{Example ABM$_2$}
Consider $s=2$ to obtain a method of 3rd order. 

\begin{enumerate}
	
	\item Starting procedure:
	
	\begin{enumerate}
		
		\item
		Compute $y_1$ with a method with order of accuracy at least $3$, for instance with the fourth-order accurate RK4 (\cref{sec:RK4}).
		
		\item Set $f_{0} = f(t_{0},y_{0})$.
		
	\end{enumerate}

	\item Iteration: for $k=0,1,2,\ldots$
	
	\begin{enumerate}
		\item Set $f_{k+1} = f(t_{k+1},y_{k+1})$.
		\item Set \[\tilde y_{k+2}=y_{k+1}+h\left({\frac {3}{2}}f_{k+1}-{\frac {1}{2}}f_{k}\right).\]
        
		\item Solve 
        \[y_{k+2}=y_{k+1}+h\left({\frac {5}{12}}f(t_{k+2},y_{k+2})+{\frac {8}{12}}f_{k+1}-{\frac {1}{12}}f_k\right)\]
for $y_{k+2}$ using an iterative solver initialized with $\tilde{y}_{k+2}$ as an initial guess.

	\end{enumerate}

\end{enumerate}

\subsection{Backward differentiation formulae (BDF)}\label{sec:BDF}

Another important class of linear multi-step methods are {\em backward differentiation formulae} (BDF), which are particularly suited for the numerical solution of stiff differential equations \cite[\S 7.5]{DAmbrosio2023}.
Rather than using function evaluations of previous steps to compute the next iterate, like AB and ABM, BDF reuses the iterates of previous steps. The formulas are given as follows:

\begin{align*}
	\text{(BDF1)} \quad
	& y_{k+1} = y_k + h\, f(t_{k+1}, y_{k+1}) \\
	\text{(BDF2)} \quad
	& y_{k+2} = \frac{4}{3} y_{k+1} - \frac{1}{3} y_k + \frac{2}{3} h\, f(t_{k+2}, y_{k+2}) \\
	\text{(BDF3)} \quad
	& y_{k+3} = \frac{18}{11} y_{k+2} - \frac{9}{11} y_{k+1} + \frac{2}{11} y_k + \frac{6}{11} h\, f(t_{k+3}, y_{k+3}) \\
	\text{(BDF4)} \quad
	& y_{k+4} = \frac{48}{25} y_{k+3} - \frac{36}{25} y_{k+2} + \frac{16}{25} y_{k+1} - \frac{3}{25} y_k + \frac{12}{25} h\, f(t_{k+4}, y_{k+4}) \\
	\text{(BDF5)} \quad
	& y_{k+5} = \frac{300}{137} y_{k+4} - \frac{300}{137} y_{k+3} + \frac{200}{137} y_{k+2} - \frac{75}{137} y_{k+1} \\
	& \qquad + \frac{12}{137} y_k + \frac{60}{137} h\, f(t_{k+5}, y_{k+5}) \\
	\text{(BDF6)} \quad
	& y_{k+6} = \frac{360}{147} y_{k+5} - \frac{450}{147} y_{k+4} + \frac{400}{147} y_{k+3} - \frac{225}{147} y_{k+2} \\
	& \qquad + \frac{72}{147} y_{k+1} - \frac{10}{147} y_k + \frac{60}{147} h\, f(t_{k+6}, y_{k+6})
\end{align*}

As the formulas are implicit, each step requires solving a nonlinear equation, which may be done with a root-finding method such as the full or simplified Newton method, while fixpoint iterations might exhibit convergence issues for highly stiff problems \cite{kotsireas2022surveymethodssolvingsystems,kotsireas2022surveyIImethodssolvingsystems}.
Notice that BDF1 is the implicit Euler method. BDF$m$ ($m=2,\ldots,6$) constitutes a linear multi-step method of order $m$. Due to stability issues, no BDF of order higher than $m=6$ is used.
Initialisation of the schemes can be done by obtaining the first iterates using a one-step method (e.g.\ a Runge--Kutta method) or a variable order BDF method is implemented: BDF1 is used for the first step, BDF2 for the second step, etc., until the required order $m$ is reached and the following steps can be computed with BDF$m$.

\section{Variational Integration}\label{sec:VarIntegrator}

\subsection{Variational Principles}
Many differential equations arise from a {\em variational principle}. As an example consider the motion of a particle with position vector $y$ and symmetric, positive definite mass matrix $M$ in a force field with potential $U$
\begin{equation}\label{eq:ParticleInField}
	M\ddot{y} =  -\nabla U(y).
\end{equation}
A curve $y(t)$ solves \eqref{eq:ParticleInField} with boundary conditions $y(t_0)=y_0$ and $y(t_N)=y_N$ on an interval $[t_0,t_N]$
if and only if it is stationary for the action functional
\begin{equation}\label{eq:ActionParticleInField}
S(y) = \int_{t_0}^{t_N} \left( \frac 12 \dot y(t)^\top M \dot y(t) - U(y(t)) \right)\d t
\end{equation}
in the following sense: consider a small variation $y(t) + \epsilon v(t)$ of $y$ fixing endpoints with $v(t_0)=0$, $v(t_N)=0$. Now
\begin{align*}
S(y+\epsilon v) - S(y) &= \int_{t_0}^{t_N} \left( \epsilon \dot v^\top M \dot y - U(y+\epsilon v)+U(y)\right) \d t + \mathcal{O}(\epsilon^2)\\
&= \epsilon \int_{t_0}^{t_N} \left( -v^\top M \ddot y - v^\top \nabla U(y)\right) \d t + \mathcal{O}(\epsilon^2),
\end{align*}
where we have used partial integration for the first summand of the integrand and the series expansion $U(y+\epsilon v) = U(y)+\epsilon v^\top \nabla U(y) + \mathcal{O}(\epsilon^2)$.
We obtain the variational derivative $\delta_v S(y)$ of $S$ at $y$ in the direction of $v$ as
\begin{equation}\label{eq:delVS}
\delta_v S(y) = \lim_{\epsilon \to 0} \frac{S(y +\epsilon v)-S(y)}{\epsilon}
= \int_{t_0}^{t_N}   v^\top \left( -M \ddot y - \nabla U(y)\right) \d t.
\end{equation}
By the fundamental lemma of variational calculus, the integral \eqref{eq:delVS} vanishes for all variations $v$ that fix the endpoints if and only if $y$ fulfils \eqref{eq:ParticleInField} on $[t_0,t_N]$.

More generally, a curve $y(t)$ is stationary for an action of the form
\begin{equation}\label{eq:Action}
S(y)=\int_{t_0}^{t_N} L(t,y(t),\dot y(t)) \d t
\end{equation}
with respect to smooth variations that fix endpoints if and only if it is a solution of the {\em Euler--Lagrange equations}
\begin{equation}\label{eq:EL}
\frac{\d }{\d t} \frac{\p L}{\p \dot y}(t,y(t),\dot y(t)) - \frac{\p L}{\p y}(t,y(t),\dot y(t))=0,
\end{equation}
which is equivalent to
\begin{equation}\label{eq:EL2}
\frac{\p^2 L }{\p \dot y \p \dot y} \ddot{y}
= - \frac{\p^2 L}{\p t \p \dot y} 
-\frac{\p^2 L}{\p y \p \dot y}\dot y 
+ \frac{\p L}{\p y},
\end{equation}
where each matrix of partial derivatives is evaluated at $(t,y(t),\dot y(t))$.
Here $\frac{\p^2 L }{\p \dot y \p \dot y} = \left( \frac{\p^2 L }{\p \dot y^j \p \dot y^i} \right)_{i,j=1}^n$ denotes the $n\times n$-dimensional lower right block of the Hessian matrix of $L$ with respect to $(y,\dot y)$ and $\frac{\p^2 L}{\p y \p \dot y}= \left( \frac{\p^2 L }{\p y^j \p \dot y^i} \right)_{i,j=1}^n$ the $n\times n$-dimensional lower left bock.
In components \eqref{eq:EL2} reads
\[
\sum_{j=1}^{n} \frac{\p^2 L }{\p \dot y^j \p \dot y^i} \ddot{y}^j 
= - \frac{\p^2 L}{\p t \p \dot y^i}
-\frac{\p^2 L}{\p y^j \p \dot y^i}\dot y^i + \frac{\p L}{\p y^i}, \quad i=1,\ldots,n.
\]
For a more detailed introduction into the calculus of variations we refer to \cite{arnold2006,Marsden78,gelfand2000calculus,RoubicekCalculusofVariations}.

\subsection{Variational Integrators}

Rather than rewriting the Euler--Lagrange equations \eqref{eq:EL2} as a first-order system of equations and applying a Runge--Kuta method, one can follow a more structure-preserving approach \cite{MarsdenWest2001}. For this the action functional \eqref{eq:Action} is approximated by a discrete action of the form
\[
S_\Delta((y_k)_{k=0}^N) = \sum_{k=0}^{N-1} L_d(t_k,t_{k+1},y_k,y_{k+1})
\]
with $Nh = t_0-t_N$.
An example for $L_d$ is $L_d(t_k,t_{k+1},y_k,y_{k+1}) = hL(t_k,(y_{k+1}-y_{k})/h)$. We will discuss further choices for discrete Lagrangians $L_d$ in \cref{sec:LdExamples}.

Extremizing $S_\Delta$ with respect to discrete variations $y_k + \epsilon v_k$ leaving endpoints fixed ($v_0=0$, $v_N=0$) yields the {\em Discrete Euler--Lagrange equations}
\begin{equation}\label{eq:DEL}
\frac{\p }{\p y_k }\left( L_d(t_{k-1},t_k,y_{k-1},y_{k}) + L_d(t_k,t_{k+1},y_k,y_{k+1}) \right) =0, \; k=1,\ldots,N-1.
\end{equation}
Discrete conjugate momenta are defined as $p_k^{-} = -\frac{\p }{\p y_k } L_d(t_{k},t_{k+1},y_{k},y_{k+1})$ or $p_k^{+} = \frac{\p }{\p y_k } L_d(t_{k-1},t_{k},y_{k-1},y_{k})$. Both values $p_k^{-}$, $p_k^{+}$ coincide when \eqref{eq:DEL} is fulfilled.

\subsubsection{Algorithmic Procedure}\label{sec:VariationalIntegrationProc}
When a discrete Lagrangian $L_d$ has been defined, solutions to an initial value problem \eqref{eq:EL2} with $y(t_0) = y_0$, $\dot{y}(t_0)= \dot y_0$ can be computed as follows:
\begin{enumerate}
	\item Preparation: Compute the initial conjugate momentum
	\[
	p_0 = \frac{\p L}{\p \dot y}(t_0,y_0,\dot y_0).
	\]
	
	\item\label{it:InitVariationalIntegrator} Initial Step: Solve for $y_1$
	\[p_0  = -\frac{\p }{\p y_0 } L_d(t_{0},t_1,y_{0},y_{1}).\]
	\item Iteration: For $k=1,\ldots,N-1$ solve \eqref{eq:DEL} for $y_{k+1}$
	\[\frac{\p }{\p y_k } L_d(t_{k-1},t_k,y_{k-1},y_{k}) + \frac{\p }{\p y_k } L_d(t_k,t_{k+1},y_k,y_{k+1})  =0\]
	 using the values $y_k$, $y_{k-1}$ from previous iterations or initial data. 
	
	\item Post-processing (optional):
	\begin{itemize}
		\item Conjugate momenta $p_1,\ldots,p_{N}$ can be computed in a post-processing step as
		\[p_k= \frac{\p }{\p y_k } L_d(t_{k-1},t_k,y_{k-1},y_{k}),\quad  k=1,\ldots,N\]
		\item To compute velocities $\dot y_0,\dot y_1,\ldots,\dot y_N$,
		solve for $\dot y_k$
		\begin{align*}
			p_k &= \frac{\p L}{\p \dot y}(t_k,y_k,\dot y_k), \quad k=0,\ldots,N.
		\end{align*}
	\end{itemize}

\end{enumerate}

The initial step, the iteration and the computation of velocities requires that an equation is solved. This is done by a numerical root finding method (see \cite{Rheinboldt1998} or the surveys \cite{kotsireas2022surveymethodssolvingsystems,kotsireas2022surveyIImethodssolvingsystems}) or, if the structure of $L_d$ admits, analytically.
A special case are Lagrangians that are linear in velocities (degenerate Lagrangians) and describe first-order ordinary differential equations. These are treated in \cite{kraus2017projectedvariationalintegratorsdegenerate,RowleyMarsden2002}.



\subsubsection{Important discrete Lagrangians}\label{sec:LdExamples}
Given a continuous Lagrangian $L(t,y,\dot y)$ and a step-size $h>0$, popular choices of discrete Lagrangians are
\[
L_d(t_k,t_{k+1},y_k,y_{k+1})
= hL\left(\alpha t_k+(1-\alpha)t_{k+1},\alpha y_k+(1-\alpha)y_{k+1}, \frac{y_{k+1}-y_k}{h}\right)
\]
and
\[
L_d(t_k,t_{k+1},y_k,y_{k+1})
= \alpha  hL\left(t_k,y_k, \frac{y_{k+1}-y_k}{h}\right)
+ (1-\alpha) h L\left(t_{k+1},y_{k+1},\frac{y_{k+1}-y_k}{h}\right).
\]
Here $\alpha$ is a parameter $\alpha \in [0,1]$. For $\alpha=\frac 12$, i.e.\
\[
L_d(t_k,t_{k+1},y_k,y_{k+1})
=hL\left( \frac {t_k+t_{k+1}}2,\frac {y_k+y_{k+1}}2, \frac{y_{k+1}-y_k}{h}\right)
\]
and
\[
L_d(t_k,t_{k+1},y_k,y_{k+1})
= \frac h2 L\left(t_k,y_k, \frac{y_{k+1}-y_k}{h}\right)
+ \frac h2 L\left(t_{k+1},y_{k+1},\frac{y_{k+1}-y_k}{h}\right).
\]
the variational integrators are called {\em variational midpoint rule} or {\em variational trapezoidal rule}, respectively. These are second-order methods, while all other choices of $\alpha$ yield first-order methods \cite{MarsdenWest2001}.

\subsubsection{Example (Particle in a field, variational trapezoidal rule)}
For the Lagrangian $L(y,\dot y) = \frac 12 \dot y^\top M \dot y - U(y)$ of \eqref{eq:ActionParticleInField}, the variational trapezoidal rule yields the discrete Lagrangian
\[
L_d(y_k,y_{k+1}) = \frac 1 {2h} (y_{k+1}-y_k)^\top M (y_{k+1}-y_k) - \frac  {h}2 \left( U(y_k) + U(y_{k+1})\right).
\]
Given initial position and velocity $(y_0, \dot y_0)$ and step-size $h>0$, we follow the procedure of \cref{sec:VariationalIntegrationProc} (assuming invertibility of the mass matrix $M$).

\begin{enumerate}

    \item Preparation: $p_0 = M \dot y_0$
 
	\item Initial Step:
	\[
	y_1 = y_0 + h M^{-1} \left(p_0 -  \frac{h}{2} \nabla U(y_0)\right).
	\]
	
	\item Iteration: For $k=1,\ldots,N-1$ set
	\[
	y_{k+1} = 2y_k-y_{k-1} - h^2 M^{-1} \nabla U(y_k).
	\]
	
	\item Post-processing (optional):
	\begin{itemize}
		
		\item Conjugate momenta:
		\[
		p_k = M \left(\frac{y_k-y_{k-1}}{h}\right) - \frac{h}{2} \nabla U(y_k), \quad k=1,\ldots,N
		\]
		
		\item Velocities:
		\[
		\dot y_k = M^{-1} p_k, \quad k=0,\ldots, N.
		\]

	\end{itemize}
	
\end{enumerate}

\begin{figure}
    \centering
    \includegraphics[width=0.45\linewidth]{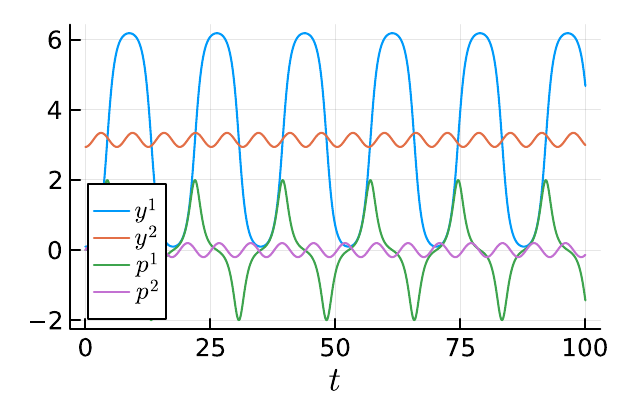}
    \includegraphics[width=0.45\linewidth]{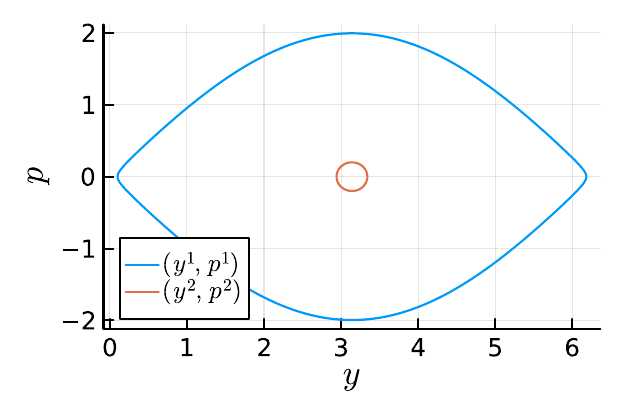}\\
    \includegraphics[width=0.45\linewidth]{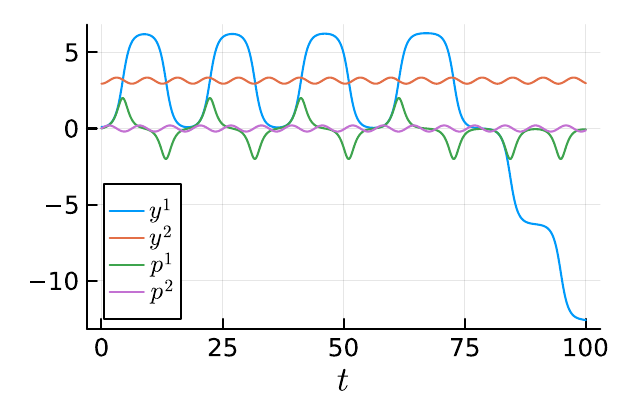}
    \includegraphics[width=0.45\linewidth]{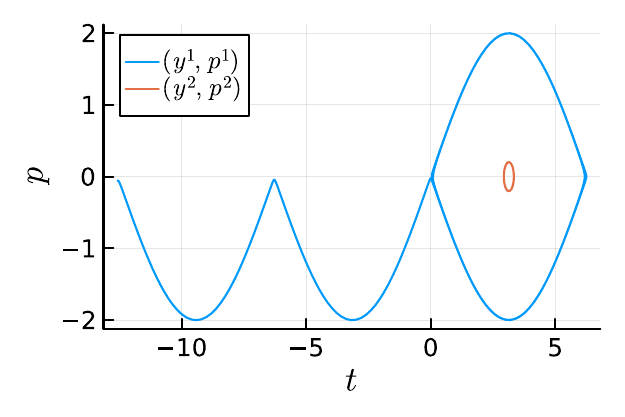}
    \caption{Uncoupled 2-pendulum. Top row: Variational trapezoidal rule, bottom row: explicit midpoint rule (not structure-preserving). Both are second-order methods.}
    \label{fig:varIntegratorExperiment}
\end{figure}

\begin{figure}
    \centering
    \includegraphics[width=0.4\linewidth]{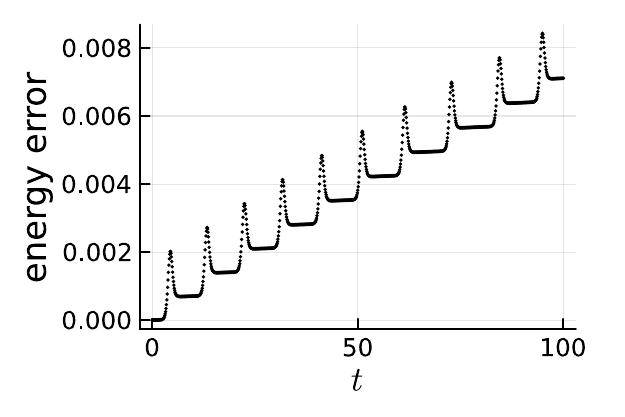}
    \includegraphics[width=0.4\linewidth]{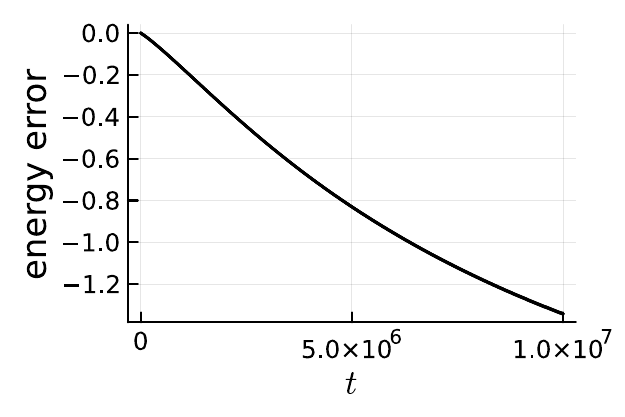}\\
    \includegraphics[width=0.4\linewidth]{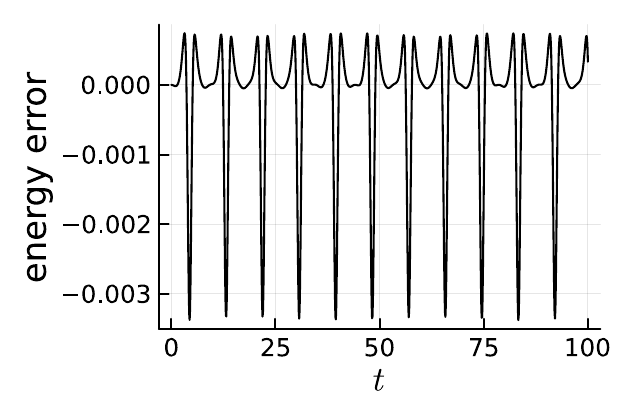}
    \includegraphics[width=0.4\linewidth]{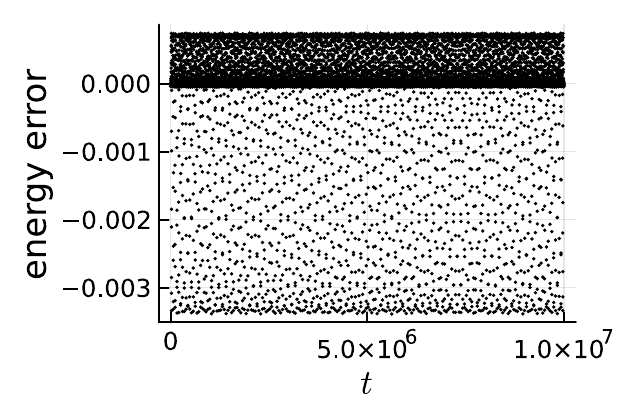}
    \caption{Energy errors for dynamics of \cref{fig:varIntegratorExperiment}.
    Top-left: explicit midpoint rule (not structure-preserving, 2nd order),
    top-right: RK4 (not structure-preserving, 4th order),
    bottom: variational trapezoidal rule, short-term (left) and long-term simulation (right) -- only every $10^4$th calculated point is plotted. Notice the different time scales $[0,10^2]$ and $[0,10^7]$ on the left and right column of the figure, respectively.}\label{fig:varIntegratorExperimentEnergy}
\end{figure}

\Cref{fig:varIntegratorExperiment} shows the computed dynamics for an uncoupled 2-pendulum with potential $U(y)=\cos(y^1)+\cos(y^2)$, mass matrix $M=\mathrm{Id}_2$, step-size $h=0.1$, initial value $(y_0,\dot y_0)=((0.1,\pi-0.2),(0,0))$ with the variational trapezoidal rule and, for comparison, with the explicit midpoint rule applied to the first-order formulation
\begin{equation}
    \label{eq:ParticleInField1stOrder}
\begin{pmatrix}
    \dot y\\ \dot p
\end{pmatrix}
    =
\begin{pmatrix}
    M^{-1} p \\ -  \nabla U(y)
\end{pmatrix}  
\end{equation}
of \eqref{eq:ParticleInField}. As the pendulum is uncoupled, this corresponds to a pendulum in two different simulation scenarios.
The true dynamics conserves the total energy $E(y,\dot y)=\dot y^\top M \dot y + U(y)$. Energy errors are plotted in \cref{fig:varIntegratorExperimentEnergy}. The energy error behaviour for the variational trapezoidal rule is oscillatory and remains bounded even on very long time-intervals.
Indeed, excellent energy behaviour is guaranteed for variational integrators \cite{HLW2013} and can be contrasted to the typical energy growth or decrease of non-structure preserving methods such as the explicit midpoint rule or RK4 (\cref{fig:varIntegratorExperimentEnergy}), which can quickly lead to qualitatively incorrect results (\cref{fig:varIntegratorExperiment}).
Variational integrators show qualitatively better behaviour than non-structure-preserving approaches, even when these are of higher order as shown in \cref{fig:varIntegratorExperimentEnergy}. Therefore, structure-preserving approaches are the preferred choice for long-term simulations of mechanical systems.

For an extensive review of variational integrators and discrete mechanics we refer to \cite{MarsdenWest2001}.
Higher order variational approaches can be found in \cite{OberBloebaum2015}.


\section{Composition and splitting methods}\label{sec:CompositionSplittingMethods}
	
\subsection{Composition methods for order increase}
Lower order numerical methods are typically cheaper per step than higher order methods. 
While for moderate accuracy requirements, numerical methods of low or moderate order can be computationally more efficient than high order methods, the higher per-step computational complexity of higher order methods pays off eventually when strict accuracy requirements are present. 

Composition methods combine methods of lower order to a method of higher order at the cost of increasing the per-step complexity of the method.
Composition methods are convenient to implement, as they consist of several subsequent applications of the base method for suitably scaled step-sizes. Another reason for their popularity is that structure-preserving properties of the base method are not destroyed under composition. Thus, high order, structure preserving methods can be constructed \cite{McLachlan2002,McLachlan2002Composition,BlanesCasasMurua2024}. However, the technique applies to general methods.

\subsubsection{Composition with the adjoint of a method}

If $(t_{k+1},y_{k+1}) = \Psi_h(t_k,y_k)$ denotes a 1-step method, then the corresponding {\em adjoint method} $\Psi_h^\ast$ is given as $\Psi_h^\ast = (\Psi_{-h})^{-1}$, i.e.\ $\Psi_h^\ast(t_k,y_k)$ describes the solution of $\Psi_{-h}(t_{k+1},y_{k+1}) = (t_k,y_k)$ for $(t_{k+1},y_{k+1})$. For instance, the adjoint to the explicit Euler method $y_{k+1} = y_k + h f(t_{k},y_k)$ is the implicit Euler method $y_{k+1} = y_k + h f(t_{k+1},y_{k+1})$.

The composition of a one-step method $\Psi_h$ of order $p=1$ can be increased to order 2 by forming
\[
\Psi_{h/2} \circ \Psi_{h/2}^\ast \quad \text{or} \quad \Psi_{h/2}^\ast \circ \Psi_{h/2}.
\]
Here $\circ$ denotes the composition of functions, i.e.\ $(\Psi_{h/2} \circ \Psi_{h/2}^\ast)(t_k,y_k)=\Psi_{h/2}(\Psi_{h/2}^\ast(t_k,y_k))$.
Applied to the explicit Euler method $\Psi_h$ we obtain the implicit midpoint rule (\cref{sec:MP}) and the trapezoidal rule (\cref{sec:trapezoidal}), respectively. These are of order 2.

A composition method of order $4$ can be constructed from a first-order 1-step method $\Psi_{h}$ as
\[
\Psi_{\alpha_5 h} \circ \Psi_{\beta_5 h}^\ast \circ \ldots \circ \Psi_{\alpha_1 h} \circ \Psi_{\beta_1 h}^\ast
\]
with \begin{multicols}{3}
\begin{align*}
	\alpha_1 &= \beta_5 = \frac{146+5\sqrt{19}}{540}\\
	\alpha_2 &= \beta_4 = \frac{-2+10\sqrt{19}}{135}
\end{align*}\break
\begin{align*}
	\alpha_3 &= \beta_3 = \frac 15
\end{align*}\break
\begin{align*}
	\alpha_4 &= \beta_2 = \frac{-23-20\sqrt{19}}{270}\\
	\alpha_5 &= \beta_1 = \frac{14-\sqrt{19}}{108}.
\end{align*}
\end{multicols}
The scheme goes back to McLachlan \cite{McLachlan1995}, also see \cite[§V.3.1]{HLW2013}.

\subsubsection{Triple jump}
Let $(t_{k+1},y_{k+1}) = \Psi_h(t_k,y_k)$ denote the calculation of the approximate solution $y_{k+1}$ to $\dot y = f(t,y)$ at time $t_{k+1}=t_k+h$ by a 1-step method $\Psi_h$ of order $p$, where $p$ must be even (for instance, implicit midpoint rule or trapezoidal rule, where $p=2$). Let
\[
\gamma_1=\gamma_3 = \frac 1 {2-2^{1/(p+1)}}, \quad 
\gamma_2 = - \frac {2^{1/(p+1)}} {2-2^{1/(p+1)}}.
\]
Then the following composition is of order at least $p+1$:
\begin{equation}\label{eq:TripleJump}
	(t_{k+1},y_{k+1}) = \Psi_{\gamma_3 h}\Big(\Psi_{\gamma_2 h}\big(\Psi_{\gamma_1 h}(t_k,y_k)\big)\Big),
\end{equation}
compactly written as $\Psi_{\gamma_3 h} \circ \Psi_{\gamma_2 h} \circ \Psi_{\gamma_1 h}$.

There exist many other options for increasing a method's order by forming appropriate compositions, such as Suzuki's Fractals \cite{SUZUKI1990,HLW2013}. A detailed review of such techniques is supplied in \cite{BlanesCasasMurua2024}.


\subsubsection{Experiment}

\begin{figure}
	\centering
	\includegraphics[width=0.45\linewidth]{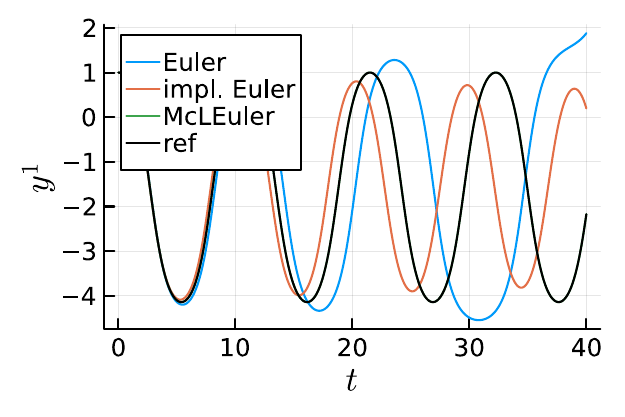}
	\includegraphics[width=0.45\linewidth]{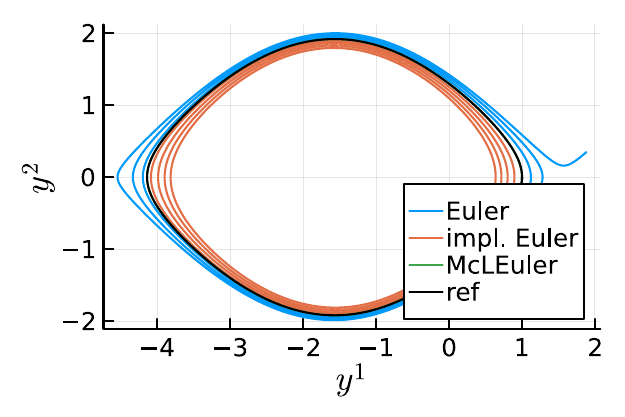}\\
	\includegraphics[width=0.45\linewidth]{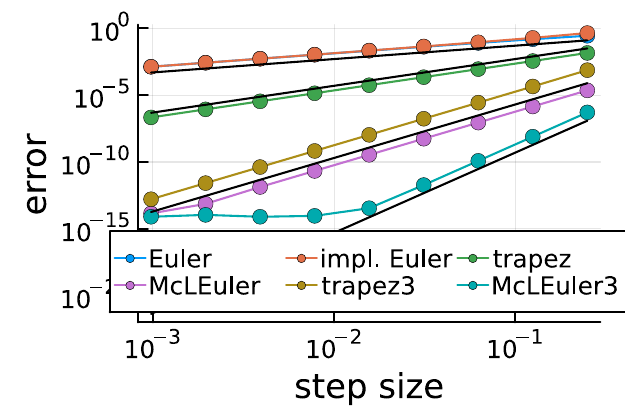}
	\caption{Convergence plots and dynamics and phase plots for various composition methods. In the dynamics and phase plots the method McLEuler is visually not distinguishable from the reference.}
	\label{fig:CompositionExperiment}
\end{figure}

\Cref{fig:CompositionExperiment} bottom shows a convergence plot for the Euler method, implicit Euler, the trapezoidal rule as composition of Euler and implicit Euler, the order 4 composition of McLachlan applied to the Euler method ``McLEuler", the triple jump strategy applied to the trapezoidal rule ``trapez3" and to McLEuler, denoted ``McLEuler3". The test problem is the equation $\dot y(t)=y(t)$, $y(0)=1$ with exact solution $y(t)=e^t$. Black solid lines show reference lines for order 1, 2, 4, 6 convergence. The methods show the expected order. Saturation occurs close to machine precision for ``McLEuler3". Notice that McLEuler and trapez3 have the same order of convergence but McLEuler has a better error constant. Indeed, coefficients of McLEuler have been chosen to minimize the method's error constant \cite{McLachlan1995}. 

The top row of \cref{fig:CompositionExperiment} applies several of the composition methods to the system of a mechanical pendulum of mass 1, $(\dot y^1(t),\dot y^2(t))= (y^2(t),-\cos(y^1(t)))^\top$, initialised at $y(0)=(1,0)^\top$ with step-size $h=0.01$. One can clearly see that the 4th order method McLEuler is much more accurate than the lower order methods Euler and implicit Euler. 

\subsection{Splitting methods}
Consider the autonomous system $\dot y(t)=f(y(t))$. When the right hand side of the differential equation can be split into two summands
\begin{equation}\label{eq:SplitODE}
\dot y(t) = f(y(t)) = f_1(y(t)) + f_2(y(t))
\end{equation}
such that each subsystem $\dot y(t) = f_1(y(t))$ and $\dot y(t)=f_2(y(t))$ can be integrated exactly, then {\em Splitting methods} can be applied to approximate a solution $y$ to \eqref{eq:SplitODE}. These compute compositions of the exact flow of both equations as detailed in the following.
Naturally, exact flows respect the structural properties of the vector fields, such as being symmetric, Hamiltonian, or divergence-free. Their composition then shares the corresponding geometric property with the exact flow, which results in better long-term behaviour of the integrator.
This explains the popularity of splitting methods in the context of structure-preserving numerical integration \cite{McLachlan2002}.

Returning to the example of a particle in a potential field in first-order formulation \eqref{eq:ParticleInField1stOrder} now with variable $y=(q,p)^\top$ (position and momenta)
\begin{equation}
	\label{eq:ParticleInField1stOrderQP}
	\begin{pmatrix}
		\dot q\\ \dot p
	\end{pmatrix}
	=
	\begin{pmatrix}
		M^{-1} p \\ - \nabla U(q)
	\end{pmatrix} 
\end{equation}
the differential equation \eqref{eq:ParticleInField1stOrderQP} can be split into 
\begin{align}
	\label{eq:ParticleInField1stOrderQPSplit}
	\dot y = \begin{pmatrix}
		\dot q\\ \dot p
	\end{pmatrix}=
	\begin{pmatrix}
		M^{-1} p \\ 0
	\end{pmatrix} = f_1(y),  && \dot y = \begin{pmatrix}
		\dot q\\ \dot p
	\end{pmatrix}
	=
	\begin{pmatrix}
		0 \\ -  \nabla U(q)
	\end{pmatrix}  = f_2(y).
\end{align}

Given initial data $t, y = (q,p)$ and a time-step $h$, each system can be integrated exactly. We obtain two flow maps as follows:
\begin{align*}
	\label{eq:ParticleInField1stOrderQPIntegrate}
	\Phi^1_h(y) &= \Phi^1_h (q,p) = \begin{pmatrix}
		q+h M^{-1} p \\
		p
	\end{pmatrix} \\
	\Phi^2_h(y) &= \Phi^2_h (q,p) = \begin{pmatrix}
	q \\
	p - h\nabla U(q)
	\end{pmatrix}.
\end{align*}

The {\em Lie-Trotter splitting} computes the composition
\begin{align*}
	t_{k+1} &= t_k + h\\
y_{k+1} &= \Psi_h(y_k) := \Phi^2_{h}(\Phi^1_{h}(y_k)).
\end{align*}
For the splitting \eqref{eq:ParticleInField1stOrderQPSplit} the Lie-Trotter composition yields
\begin{align*}
\begin{pmatrix}
	q_k^{(1)}\\ p_k^{(1)}
\end{pmatrix} = y_{k}^{(1)} & = \Phi^1_{h}(y_k) 
=\begin{pmatrix}
	q_k+ h M^{-1} p_k \\
	p_k
\end{pmatrix}\\
y_{k+1} & = \Phi^2_{h}(y_{k}^{(1)})
=\begin{pmatrix}
	q_{k}^{(1)} \\
	p_{k}^{(1)} - h\nabla U(q_{k}^{(1)})
\end{pmatrix}.
\end{align*}

The Lie-Trotter splitting method $\Psi_h$ does not compute the exact flow of \eqref{eq:SplitODE} whenever the flows $\Phi^1_{h}$, $\Phi^2_{h}$ do not commute, i.e.\ $\Phi^1_{h} \circ \Phi^2_{h} \not = \Phi^2_{h} \circ \Phi^1_{h}$ (as in our example). Instead, the Lie-Trotter Splitting is a first-order method. 

A second-order splitting method is given by the {\em Strang-Splitting method}
\begin{align*}
	t_{k+1} &= t_k + h\\
	y_{k+1} &= \Psi_h(y_k) := \Phi^1_{\frac 12 h}(\Phi^2_{h}(\Phi^1_{\frac 12 h}(y_k))),
\end{align*}

For the splitting \eqref{eq:ParticleInField1stOrderQPSplit} the Strang composition yields
\begin{align*}
\begin{pmatrix}
	q_k^{(1)}\\ p_k^{(1)}
\end{pmatrix} 
= y_{k}^{(1)} & = \Phi^1_{\frac 12 h}(y_k) 
	=\begin{pmatrix}
		q_k+ \frac 12 h M^{-1} p_k \\
		p_k
	\end{pmatrix}\\
\begin{pmatrix}
	q_k^{(2)}\\ p_k^{(2)}
\end{pmatrix} 
= y_{k}^{(2)} & = \Phi^2_{h}(y_{k}^{(1)})
	=\begin{pmatrix}
		q_{k}^{(1)} \\
		p_{k}^{(1)} - h\nabla U(q_{k}^{(1)})
	\end{pmatrix}\\
	y_{k+1} & = \Phi^1_{\frac 12 h}(y_k^{(2)}) 
	=\begin{pmatrix}
		q_k^{(2)}+ \frac 12 h M^{-1} p_k^{(2)} \\
		p_k^{(2)}
	\end{pmatrix}
\end{align*}

\subsubsection{Summary Lie-Trotter and Strang Splitting}
Let us summarise the general procedure.

\begin{enumerate}

\item Consider an autonomous differential equation $\dot y(t) = f(y(t))$.

\item Find a splitting $f(y)=f_1(y)+f_2(y)$ such that each subsystem $\dot y(t) = f_1(y(t))$ and $\dot y(t)=f_2(y(t))$ can be integrated exactly, denoting the exact flow maps for a time-step $h$ by $\Phi_h^1$, $\Phi_h^2$.

\item To initial conditions $(t_k,y_k)$ compute
\begin{itemize}
	\item the Lie-Trotter composition (first-order approximation to the exact flow)
	\begin{align*}
		t_{k+1} &= t_k + h\\
		y_{k}^{(1)} & = \Phi^1_{h}(y_k) \\
		y_{k+1} & = \Phi^2_{h}(y_{k}^{(1)})		
	\end{align*}
	
	\item or the Strang composition (second-order approximation to the exact flow)
	\begin{align*}
		t_{k+1} &= t_k + h\\
		y_{k}^{(1)} & = \Phi^1_{\frac 12 h}(y_k) \\
		y_{k}^{(2)} & = \Phi^2_{h}(y_k) \\
		y_{k+1} & = \Phi^1_{\frac 12 h}(y_{k}^{(2)}).
	\end{align*}
\end{itemize}

\end{enumerate}

\begin{figure}
	\centering
 \includegraphics[width=0.45\linewidth]{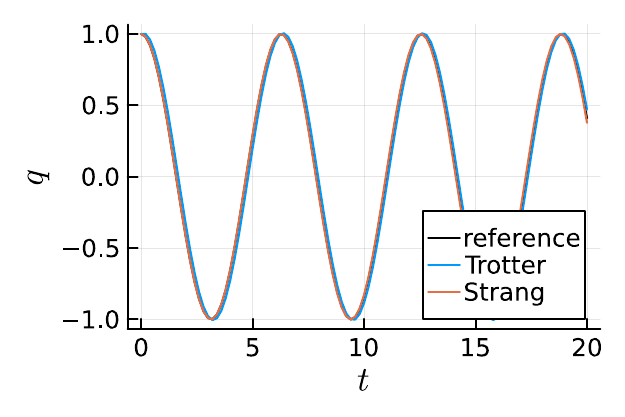}
	\includegraphics[width=0.45\linewidth]{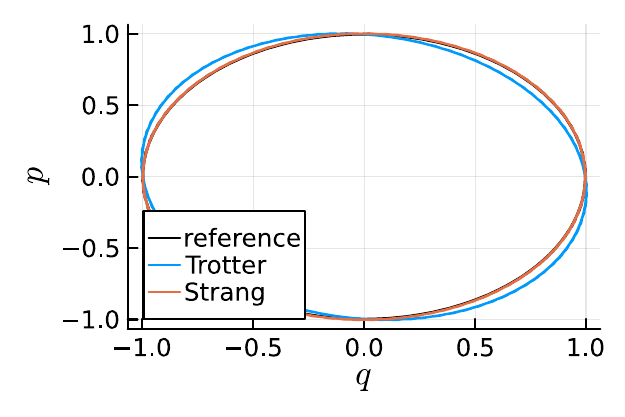}
	\caption{Lie-Trotter and Strang splitting applied to \eqref{eq:ParticleInField1stOrderQP} with potential $U(q)=1/2 q^2$, mass $M=1$, step-size $h=0.2$. While both methods capture essential features of the dynamics (periodicity), the first-order Trotter splitting method has a larger phase shift. The second-order Strang splitting solution almost covers the reference solution.}
	\label{fig:SplittingExperiment}
\end{figure}

\Cref{fig:SplittingExperiment} shows the orbits for an application of the Lie-Trotter and Strang splitting scheme for the particle in a field problem \eqref{eq:ParticleInField1stOrderQP} with potential $U(q)=1/2 q^2$, mass $M=1$, step-size $h=0.2$. Both methods reproduce the periodicity of the dynamics. However, the second-order Strang-Splitting solution has a smaller phase shift than the first-order Lie-Trotter solution.

\Cref{sec:SI} will discuss {\em symplecticity}, which is an important geometric property that flow maps of Hamiltonian vector fields posses. Indeed, the flows $\Phi_h^1$, and $\Phi_h^2$ in the example and therefore their composition $\Psi_h$ (the numerical flow) are symplectic. Indeed, preservation of symplecticity in numerical integration is related to good energy behaviour, which links to the preservation of periodic orbits in this example.
For the preservation of further geometric properties, such as divergence freeness or symmetries, using splitting methods we refer to \cite{McLachlan2002}.

\subsubsection{Extension}
\paragraph{Non-autonomous systems}
The above methods can also be applied to non-autonomous differential equations $\dot y(t) = f(t,y(t)) = f_1(t,y(t))+f_2(t,y(t))$ by autonomising the equation: for a variable $\tilde y = (\tau,y)^\top$ consider the autonomous system
\begin{equation}\label{eq:autonomous}
	\dot {\tilde y}(t)
	= \begin{pmatrix}
		\dot \tau(t) \\
		\dot y(t) 
	\end{pmatrix}
	= \begin{pmatrix}
		 1 \\
		f(\tau(t),y(t))
	\end{pmatrix}  = \underbrace{\begin{pmatrix}
	\frac 12  \\
	f_1(\tau(t),y(t))
	\end{pmatrix} }_{=:\tilde f_1(\tilde y(t))}
	+ \underbrace{\begin{pmatrix}
	\frac 12  \\
	f_2(\tau(t),y(t))
	\end{pmatrix}}_{=:\tilde f_2(\tilde y(t))}.
\end{equation}
Now splitting methods can be applied to 
\begin{equation}\label{eq:autonomousSplit}
	 \dot {\tilde y} = \tilde f(\tilde y)	 = \tilde f_1(\tilde y) + \tilde f_2(\tilde y)
\end{equation}
without issues.

\paragraph{Further splitting methods}
Higher order splitting methods can be obtained by applying the composition technique with the  Lie-Trotter or Strang method. Moreover, splittings with more than two components can be considered. For this and for a more extensive overview of splitting methods, we refer to \cite{BlanesCasasMurua2024,McLachlan2002}.
Additionally, for splittings \eqref{eq:autonomousSplit}, where $f_1$ is linear and $f_2$ is nonlinear, {\em exponential integrators} can be applied. See \cite{Hochbruck_Ostermann_2010} details.

\section{Symplectic Integration}\label{sec:SI}

\subsection{Symplecticity and energy conservation}

The idea of structure-preserving numerical integration is as follows: When a differential equation has a geometric property, such as energy conservation, it is beneficial when the numerical solution preserves this property. 

In particular, good energy conservation properties are an important feature for stable and efficient long-term simulations. Denoting again $y=(q,p)^\top \in \R^n \times \R^n$ (position and momenta), for a Hamilton function $H(q,p)$ Hamilton's equations are given as
\begin{equation}\label{eq:HamiltonsEquations}
	\begin{pmatrix}
		\dot q \\ \dot p
	\end{pmatrix}
	=
	\begin{pmatrix}
		\nabla_p H(q,p)\\
		-\nabla_q H(q,p)
	\end{pmatrix}
\end{equation}
For instance, the dynamics \eqref{eq:ParticleInField1stOrderQP} corresponds to a Hamiltonian $H(q,p) = \frac 12 p^\top M^{-1} p + U(q)$ with symmetric, positive definite mass matrix $M$. The Hamiltonian $H$ corresponds to the total energy consisting of kinetic and potential energy. The flow map $\Phi_t(q,p)$ at time $t$ to \eqref{eq:HamiltonsEquations} is symplectic, i.e.\ its Jacobian $D\Phi_t(q,p)$ fulfils
\begin{equation}\label{eq:symplectic}
D\Phi_t(q,p)^\top J D\Phi_t(q,p) = J , \quad J = \begin{pmatrix}
	0 & -\mathrm{Id}_n\\
	\mathrm{Id}_n &0
\end{pmatrix}
\end{equation}
for all $(q,p)$ and small enough times $t>0$. Moreover, the flow leaves the Hamiltonian $H$ invariant, i.e.\ $H \circ \Phi_t = H$ (energy preservation).

\begin{figure}
	\centering
	\includegraphics[width=0.32\linewidth]{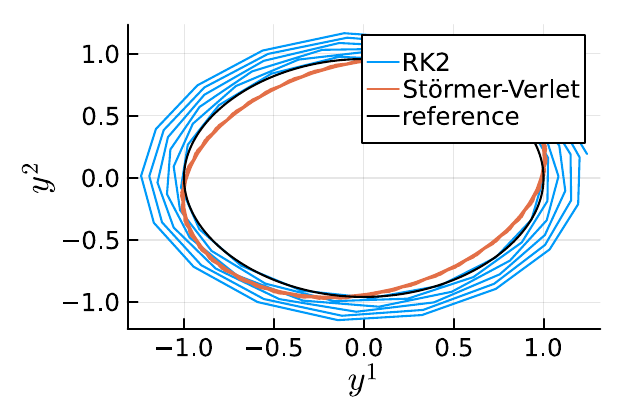}
	\includegraphics[width=0.32\linewidth]{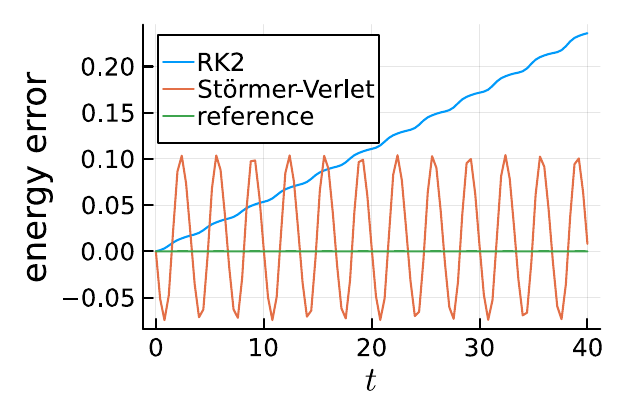}
	\includegraphics[width=0.32\linewidth]{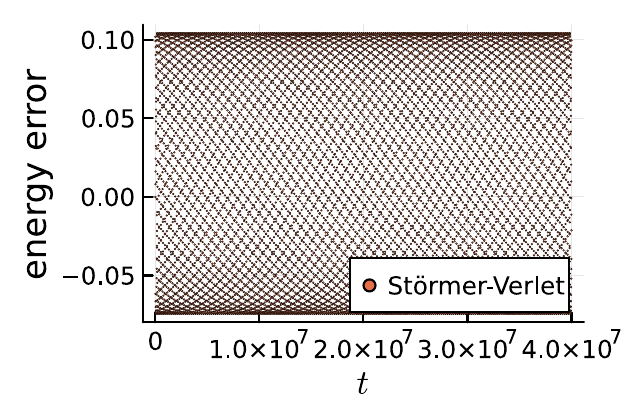}
	\caption{Phase plot and energy errors for the (non-symplectic) second-order explicit midpoint rule (\cref{sec:RK2}) and the symplectic Störmer-Verlet scheme (\cref{sec:StoermerVerletHamiltonian}) on the friction-less pendulum equation \eqref{eq:HamiltonsEquations} with $H(q,p) = \frac 12 p^2 - \cos(q)$. In the long-term energy error plot to the right only every 8.000th point is plotted.}
	\label{fig:LongTermEnergy}
\end{figure}

When for every smooth Hamiltonian $H$ a numerical method applied to \eqref{eq:HamiltonsEquations} has a symplectic numerical flow $\Psi_h$ fulfilling $D\Psi_h(q,p)^\top J D\Psi_h(q,p) = J$, just as the exact flow \eqref{eq:symplectic}, then the method is called {\em symplectic}. Symplecticity of a method implies that it conserves energy up to a small oscillation on exponentially long time intervals when numerically integrating \eqref{eq:HamiltonsEquations} \cite{HLW2013,LeimkuhlerReich2005,DAmbrosio2023}. Symplectic methods, therefore, show excellent energy behaviour.
\Cref{fig:LongTermEnergy} shows an experiment with $M=1$, $U(q)=-\cos(q)$ (pendulum) comparing the energy behaviour of a symplectic and a non-symplectic method. The growing energy of the non-symplectic method corresponds to the trajectory spiralling outwards, while the symplectic method correctly reproduces the periodic behaviour.
A long-term simulation shows that its energy remains stable even for very long integration times with a moderately large step-size. This explains the popularity of symplectic methods for the integration of \eqref{eq:HamiltonsEquations}.


\subsection{Symplectic integrators}

We show the formulas of various popular symplectic integrators applied to \eqref{eq:HamiltonsEquations} with step-size $h>0$ and initial values $(q(t_0),p(t_0))=(q_0,p_0)$.

\subsubsection{Implicit midpoint rule (2nd order)}

The implicit midpoint rule (\cref{sec:MP}) applied to \eqref{eq:HamiltonsEquations} the equations read
\begin{align*}
	q_{k+1} &= q_k + h \nabla_p H((q_{k+1}+q_k)/2,(p_{k+1}+p_k)/2)\\
	p_{k+1} &= p_k - h \nabla_q H((q_{k+1}+q_k)/2,(p_{k+1}+p_k)/2).
\end{align*}

The solution $(q_{k+1},p_{k+1})$ can be obtained as $q_{k+1}=q_k+ h{\dot Q}$, $p_{k+1} = p_k+h{\dot P}$, where $h{\dot Y}=(h{\dot Q},h{\dot P})^\top$ are obtained from a fixpoint iteration of
\begin{align*}
	F(h{\dot Y})&=F(h{\dot Q},h{\dot P})\\
	&= (h\nabla_p H(q_k+h{\dot Q}/2,p_k+h{\dot P}/2),-h\nabla_q H(q_k+h{\dot Q}/2,p_k+h{\dot P}/2))^\top.
\end{align*}

The method is a second-order method and symplectic.

\subsubsection{Störmer-Verlet (2nd order)}\label{sec:StoermerVerletHamiltonian}

An application of the Störmer-Verlet scheme (\cref{sec:StoermerVerlet}) to \eqref{eq:HamiltonsEquations} is a symplectic method.
Depending on ordering of the variables, we obtain the following two variants.

\paragraph{Variant 1}
\begin{align*}
	q_{k+1} &= q_k + h \nabla_p H(q_{k+1},p_{k})\\
	p_{k+1} &= p_k - h \nabla_q H(q_{k+1},p_{k})
\end{align*}

This is in general an implicit method. The first equation needs to be solved numerically for $q_{k+1}$. This can be done with a root finding method such as (simplified) Newton or by applying fixpoint iterations to $F(h{\dot Q}) = h \nabla_p H(q_{k}+h{\dot Q},p_{k})$ and forming $q_{k+1}=q_k+h{\dot Q}$. Afterwards the second equation can be evaluated.

On a mechanical Hamiltonian $H(q,p)=T(p)+U(q)$ the method is explicit 
\begin{align*}
	q_{k+1} &= q_k + h \nabla_p T(p_{k})\\
	p_{k+1} &= p_k - h \nabla_q U(q_{k+1}),
\end{align*}
which explains its popularity.

\paragraph{Variant 2}
\begin{align*}
p_{k+1} &= p_k - h \nabla_q H(q_k,p_{k+1})\\
q_{k+1} &= q_k + h \nabla_p H(q_k,p_{k+1})
\end{align*}

This is in general an implicit method and the first equation needs to be solved numerically for $p_{k+1}$. This can be done with a root finding method such as (simplified) Newton or by applying fixpoint iterations to $F(h{\dot P}) = -h \nabla_q H(q_{k},p_{k}+h{\dot P})$ and forming $p_{k+1}=p_k+h{\dot P}$. Then the second equation can be evaluated.

On a mechanical Hamiltonian $H(q,p)=T(p)+U(q)$ the method is explicit 
\begin{align*}
	p_{k+1} &= p_k - h \nabla_q U(q_k)\\
	q_{k+1} &= q_k + h \nabla_p T(p_{k+1}).
\end{align*}

The method is of second order and symplectic for each variant.
Its explicitness and its symplecticity makes the method very popular for stable long-term simulations, such that it is often preferred over higher order integrators that are explicit but not structure-preserving or structure-preserving but implicit.
See \cite{HairerLubichWanner2003} for an analysis of the Störmer-Verlet scheme. 

\subsubsection{Lobatto IIIA-IIIB pairs (higher order)}\label{sec:LobattoPairs}

The following partitioned Runge--Kutta method is of order 4 and symplectic but implicit. It can be applied to the partitioned differential equation \eqref{eq:HamiltonsEquations} and is defined as the partitioned Runge--Kutta method (\cref{sec:PRK}) to the following Butcher tables:
\[\begin{array}{c|ccc}0&0&0&0\\1/2&5/24&1/3&-1/24\\1&1/6&2/3&1/6\\\hline &1/6&2/3&1/6\end{array}
\qquad
\begin{array}{c|ccc}0&1/6&-1/6&0\\1/2&1/6&1/3&0\\1&1/6&5/6&0\\\hline &1/6&2/3&1/6\end{array}
\]

Moreover, for any $s=3,4,\ldots$ a symplectic method of order $2s-2$ can be obtained as the pair of an $s$-stage Lobatto IIIA method and and $s$-stage Lobatto IIIB method \cite{HLW2013}.
Indeed, the Störmer-Verlet scheme is the first element of this series.
Tables for higher order Lobatto methods can be found in \cite{Jay2015}.
The corresponding methods are implicit and require solving of (in general nonlinear) equations in every step. This can be done using fixpoint iterations as explained for partitioned Runge--Kutta methods (\cref{sec:PRK}). A more elaborate approach is \cite{McLachlan2007}.

\subsubsection{Gauss-Legendre collocation methods (higher order)}\label{sec:GaussLegendre}

Another series of symplectic integrators are $s$-stage Gauss-Legendre methods. These are of order $2s$ and implicit. Indeed, the implicit midpoint rule (\cref{sec:MP}) is the first member of this series.
Higher order Gauss-Legendre methods are defined as Runge--Kutta methods by their Runge--Kutta tables as follows:

\paragraph{Order 4}
\[\begin{array}{c|ccc}
1/2-\sqrt{3}/6 & 1/4 & 1/4 - \sqrt{3}/6\\
1/2+\sqrt{3}/6 & 1/4 + \sqrt{3}/6 & 1/4\\ \hline
& 1/2 & 1/2
\end{array}
\]

\paragraph{Order 6}
\[\begin{array}{c|cccc}
	1/2-\sqrt{15}/10 & 5/36 & 2/9-\sqrt{15}/15 & 5/36-\sqrt{15}/30\\
	1/2&  5/36 +\sqrt{15}/24 & 2/9 & 5/36-\sqrt{15}/24\\
	1/2+\sqrt{15}/10 & 5/36 + \sqrt{15}/30 & 2/9+\sqrt{15}/15 & 5/36\\ \hline
	&5/18&4/9&5/18
\end{array}
\]

The methods are symplectic when applied to the differential equation \eqref{eq:HamiltonsEquations}. The methods are implicit and require solving of (in general nonlinear) equations in every step. This can be done using fixpoint iterations or Newton-based methods as explained for partitioned Runge--Kutta methods (\cref{sec:PRK}).
Implementation approaches tailored to symplectic Runge--Kutta methods are explored in \cite{McLachlan2007}.
For further details on symplectic numerical integrators we refer to \cite{HLW2013,LeimkuhlerReich2005,McLachlan1992,DAmbrosio2023,sanz2018numerical}. 
Some historical remarks can be found in \cite{Stuchi2002}.
%

Next to symplectic integrators, Hamiltonian boundary value methods \cite{Brugnano2010} can preserve energy of Hamiltonian dynamics up to arbitrary order.
Moreover, in many cases average vector field methods can be applied to obtain exact conservation of Hamiltonian energy \cite{Celledoni2009,Hairer2010}.
These are not covered here.

\section*{Citation information}

\noindent\colorbox{panelbg}{%
    \parbox{\dimexpr\linewidth-2\fboxsep\relax}{%
        \vspace{4pt}
        {\small\color{muted} When citing this handbook article, please cite the associated publication \cite{OffenHandbook}:}\\[6pt]
        \hspace*{6pt}\textcolor{accent}{\rule[-2pt]{2pt}{12pt}}\hspace{8pt}%
        \parbox[t]{\dimexpr\linewidth-20pt\relax}{%
            Offen, C. (2027). Solving ODEs for Nonlinear Dynamics with Symplectic and Geometric Integration.
            In V. Acary (Ed.), \emph{A WSPC Handbook of Nonlinear Dynamics, Vibrations and Acoustics: Volume II: Numeric Methods}.
            World Scientific.
            \url{https://doi.org/10.1142/14957-vol2}.
        }
        \vspace{4pt}
    }%
}

\bibliographystyle{plainurl}
\bibliography{literature}

\end{document}